\pdfoutput=1
\documentclass[11pt,reqno]{amsart}
\usepackage[T1]{fontenc}
\usepackage[utf8]{inputenc}
\usepackage{lmodern}
\usepackage{amsmath,amssymb,amsthm,mathtools}
\usepackage[a4paper,left=29mm,right=29mm,top=30mm,bottom=30mm]{geometry}
\usepackage{microtype}
\usepackage{xcolor}
\usepackage{booktabs,array,enumitem}
\usepackage{tikz}
\usetikzlibrary{arrows.meta,calc,decorations.pathreplacing,positioning}
\usepackage{pgfplots}
\pgfplotsset{compat=1.18}
\usepackage[hyphens]{url}
\definecolor{citeblue}{RGB}{0,62,168}
\definecolor{linkred}{RGB}{168,24,36}
\definecolor{urlgreen}{RGB}{0,104,74}
\definecolor{maxcol}{RGB}{204,85,0}
\definecolor{mincol}{RGB}{0,110,160}
\usepackage[colorlinks=true,citecolor=citeblue,linkcolor=linkred,urlcolor=urlgreen,
  bookmarksnumbered=true,pdflang={en},
  pdftitle={When the branches fit inside the diameter: extremal entries of Fiedler vectors on trees},
  pdfauthor={Santiago Pineda Montoya, Edisson Gallego Gonz\'alez, Jaiberth Porras Barrera, Johan Heriberto R\'ua Mu\~noz},
  pdfkeywords={Fiedler vector; algebraic connectivity; trees; longest path; hot spots; pendant paths}]{hyperref}
\usepackage[nameinlink,capitalise]{cleveref}
\newcommand{\doi}[1]{\href{https://doi.org/#1}{doi:\nolinkurl{#1}}}

\newtheorem{theorem}{Theorem}[section]
\newtheorem{lemma}[theorem]{Lemma}
\newtheorem{proposition}[theorem]{Proposition}

\newtheorem{introtheorem}{Theorem}

\newtheorem{introcorollary}[introtheorem]{Corollary}
\newtheorem{introproposition}[introtheorem]{Proposition}
\newtheorem*{lstheorem}{Theorem {\normalfont(Lederman--Steinerberger \cite[Corollary~2]{LS24})}}
\theoremstyle{definition}
\newtheorem{definition}[theorem]{Definition}
\newtheorem{example}[theorem]{Example}
\theoremstyle{remark}
\newtheorem{remark}[theorem]{Remark}
\newtheorem{question}[theorem]{Question}
\crefname{introtheorem}{Theorem}{Theorems}
\crefname{introcorollary}{Corollary}{Corollaries}
\crefname{introproposition}{Proposition}{Propositions}
\numberwithin{equation}{section}

\newcommand{\R}{\mathbb R}
\newcommand{\one}{\mathbf 1}
\newcommand{\Deg}{\operatorname{Deg}}
\newcommand{\diam}{\operatorname{diam}}
\newcommand{\spec}{\operatorname{spec}}
\newcommand{\ip}[2]{\langle #1,#2\rangle}
\newcommand{\norm}[1]{\lVert #1\rVert}
\newcommand{\dist}{\operatorname{dist}}
\newcommand{\Lc}{\mathcal L}
\newcommand{\Qc}{\mathcal Q}
\newcommand{\tip}{\operatorname{tip}}
\begin{document}

\title[Fiedler extrema when the branches fit inside the diameter]{When the branches fit inside the diameter:\\ extremal entries of Fiedler vectors on trees}

\author[S. Pineda Montoya]{Santiago Pineda Montoya}
\address{Universidad Nacional de Colombia, Medell\'in, Colombia}
\email{sapinedamo@unal.edu.co}
\thanks{Corresponding author: Santiago Pineda Montoya (\texttt{sapinedamo@unal.edu.co}).}

\author[E. Gallego Gonz\'alez]{Edisson Gallego Gonz\'alez}
\address{Universidad EAFIT, Medell\'in, Colombia}
\email{egalleg8@eafit.edu.co}

\author[J. Porras Barrera]{Jaiberth Porras Barrera}
\address{Universidad Nacional de Colombia, Leticia, Amazonas, Colombia}
\email{jporras@unal.edu.co}

\author[J. H. R\'ua Mu\~noz]{Johan Heriberto R\'ua Mu\~noz}
\address{Universidad de Antioquia, Medell\'in, Colombia}
\email{heriberto.rua@udea.edu.co}

\date{November 30, 2026}


\begin{abstract}
Let $T$ be a finite tree and $u$ a Fiedler vector of its combinatorial Laplacian. Lederman and Steinerberger proved that if every vertex $\kappa$ of a path $P_n$ carries pendant paths of length at most $\frac1{20}\min\{\kappa,n-\kappa\}$, then the extrema of $u$ are attained at the endpoints of $P_n$, and they suggested that the bound $\min\{\kappa,n-\kappa\}-1$ might suffice. The suggested bound holds, as a special case of the following result. If some diametral path of $T$ contains every vertex of degree at least three, that is, if every branch is a pendant path fitting inside the diameter, then every global maximum and every global minimum of every Fiedler vector lie at distance $\diam(T)$. The algebraic connectivity is simple except for one starlike configuration, whose Fiedler eigenspace is computed explicitly. Outside it, the endpoints of every diametral path containing all branching vertices carry the extrema, the vertices tying with them are determined by the combinatorics of $T$, and the admissible branch lengths cannot be increased at any vertex. The hypothesis cannot be weakened to the branching vertices lying on a common path: the twelve-vertex rose tree that Lefèvre identified as the smallest tree violating the longest path property is such an example, certified by hand and in exact arithmetic. The proof rests on a positivity argument that places the eigenvalue below the spectrum of every positive terminal segment of the path, grounded at its first vertex, before any resolvent comparison is made.
\end{abstract}

\maketitle

\section{Introduction}\label{sec:intro}

Where does a Fiedler vector of a tree attain its largest and its smallest values? For trees whose branches fit inside the diameter, the two extremes are always at diametral distance, and the endpoints of a prescribed diameter carry them except in one explicit configuration. This settles a question of Lederman and Steinerberger.

\subsection{The problem}\label{subsec:problem}

Let $T=(V,E)$ be a finite tree with at least two vertices, and let
\[
 L=L_T=\Deg_T-\operatorname{Adj}_T,\qquad \ip{\Phi}{L\Phi}=\sum_{\{v,w\}\in E}\bigl(\Phi(v)-\Phi(w)\bigr)^2\quad(\Phi\in\R^V),
\]
be its combinatorial Laplacian, where $\Deg_T$ is the diagonal matrix of vertex degrees and $\operatorname{Adj}_T$ the adjacency matrix; $\deg(v)$ denotes the degree of a vertex $v$. For vertices $x,y$ we write $\dist_T(x,y)$, or simply $\dist(x,y)$, for the number of edges of the path of $T$ joining them, and $\diam(T)=\max_{x,y}\dist_T(x,y)$. A path in $T$ whose length, its number of edges, equals $\diam(T)$ is called \emph{diametral}, or a \emph{longest path}. Its eigenvalues are $0=\lambda_1<\lambda_2\le\lambda_3\le\cdots$, and $\lambda_2=\lambda_2(T)$ is Fiedler's algebraic connectivity~\cite{Fie73}. Following~\cite{LS24}, a \emph{Fiedler vector} is any nonzero real vector in $\ker(L-\lambda_2 I)$; it is orthogonal to the constant vector $\one$, so it takes both signs. Fiedler vectors are the basic object of spectral partitioning~\cite{PSL90,vL07}, and they describe the long-time behavior of heat flow: if $\partial_t\Phi=-L\Phi$, then $e^{\lambda_2t}\bigl(\Phi(t)-\bar\Phi\bigr)\to\Pi\,\Phi(0)$ as $t\to\infty$, where $\bar\Phi$ is the constant vector equal to the mean of $\Phi(0)$ and $\Pi$ is the orthogonal projection onto $\ker(L-\lambda_2 I)$. For generic initial data, the hottest and the coldest vertices are therefore eventually those where a Fiedler vector is extremal.

This makes the location of the extremal entries a discrete counterpart of Rauch's hot spots conjecture~\cite{Rau75} for the first nonconstant Neumann eigenfunction of a planar domain. That conjecture holds for several classes of planar domains, among them obtuse triangles and certain symmetric domains~\cite{BB99}, lip domains~\cite{AB04} and all triangles~\cite{JM20,JM22}, and it fails in general~\cite{BW99}. For convex domains, Steinerberger~\cite{Ste20} showed that the extrema lie within a distance comparable to the inradius from the endpoints of a diameter.

For trees, the natural expectation is the \emph{longest path hypothesis}: the extremal entries of a Fiedler vector sit at the two ends of a longest path. It was formulated explicitly by Chung, Seo, Adluru and Vorperian~\cite{CSAV11}, who used Fiedler vectors to locate the ends of tubular structures in medical images. Evans~\cite{Eva11} showed that it fails: in his \emph{Fiedler rose}, a large star glued near the middle of a path captures one of the extrema. Lefèvre~\cite{Lef13} analyzed the threshold for rose trees, which consist of a path and a star joined by an edge, and enumerated all trees with at most twenty vertices: the smallest tree violating the hypothesis has twelve vertices, and the proportion of violating trees grows to $2.5\%$ at twenty vertices. Gernandt and Pade~\cite{GP19} introduced a Schur reduction of trees, located the extremal entries for caterpillars, which are trees that become a path after their leaves are removed, and studied the rose in detail. For metric trees, that is, trees whose edges are intervals, Kennedy and Rohleder~\cite{KR21} showed that the extrema of the first nontrivial eigenfunction lie at leaves, need not realize the diameter, and do realize it on star graphs. Lederman and Steinerberger~\cite{LS24} represented Fiedler vectors through a random-walk game and obtained sufficient conditions for the hypothesis. Their basic example is a path with further paths hanging from its vertices.

\begin{lstheorem}
Let $P_n$ be a path with vertices $1,2,\dots,n$, and attach to each vertex $\kappa$ an arbitrary number of paths of length at most $f(\kappa)$, where $f(\kappa)\le\frac1{20}\min\{\kappa,n-\kappa\}$. Then the global extrema of the Fiedler vector are attained at the endpoints of the longest path.
\end{lstheorem}

Right after this result the authors remark that stronger statements should hold, possibly with $f(\kappa)=\min\{\kappa,n-\kappa\}-1$~\cite[\S2.5]{LS24}. The constant $\frac1{20}$ comes from the hitting-time estimates behind their Theorem~2, and the suggested bound is close to what geometry allows: a pendant path at vertex $\kappa$ that is longer than $\min\{\kappa-1,n-\kappa\}$ makes $P_n$ stop being a longest path.

\subsection{Main results}\label{subsec:results}

The results concern the following class of trees. A vertex of degree at least three is a \emph{branching vertex}. Distances and lengths of paths count edges.

\begin{definition}\label{def:spine}
A path $P$ in a tree $T$ is a \emph{spine} if it is diametral, that is, its length equals $\diam(T)$, and it contains every branching vertex of $T$. A tree with a spine is \emph{spinal}.
\end{definition}

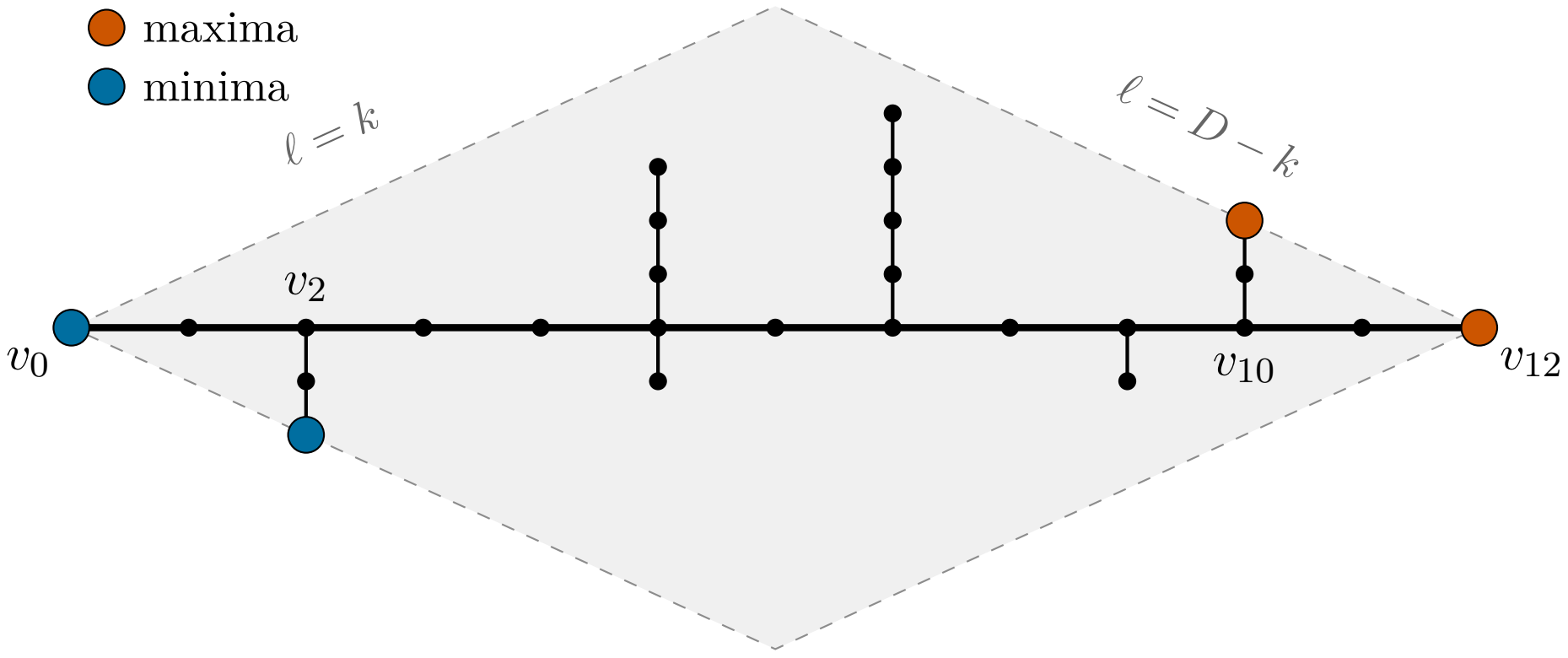
\begin{figure}[t]
\centering
\begin{tikzpicture}[x=0.92cm,y=0.42cm,
  vtx/.style={circle,fill=black,inner sep=0pt,minimum size=4pt},
  mx/.style={circle,fill=maxcol,draw=black,inner sep=0pt,minimum size=8pt},
  mn/.style={circle,fill=mincol,draw=black,inner sep=0pt,minimum size=8pt}]
 \fill[black!6] (0,0) -- (6,6) -- (12,0) -- (6,-6) -- cycle;
 \draw[black!45,dashed] (0,0) -- (6,6) -- (12,0) -- (6,-6) -- cycle;
 \draw[line width=1.6pt] (0,0) -- (12,0);
 \foreach \k in {0,...,12} \node[vtx] at (\k,0) {};
 \draw[thick] (2,0) -- (2,-2);  \node[vtx] at (2,-1) {};
 \draw[thick] (5,0) -- (5,3);   \node[vtx] at (5,1) {}; \node[vtx] at (5,2) {}; \node[vtx] at (5,3) {};
 \draw[thick] (5,0) -- (5,-1);  \node[vtx] at (5,-1) {};
 \draw[thick] (7,0) -- (7,4);   \foreach \y in {1,2,3,4} \node[vtx] at (7,\y) {};
 \draw[thick] (9,0) -- (9,-1);  \node[vtx] at (9,-1) {};
 \draw[thick] (10,0) -- (10,2); \node[vtx] at (10,1) {};
 \node[mn] at (0,0) {};  \node[mn] at (2,-2) {};
 \node[mx] at (12,0) {}; \node[mx] at (10,2) {};
 \node[below left=1pt] at (0,0) {$v_0$};
 \node[below right=1pt] at (12,0) {$v_{12}$};
 \node[above=2pt] at (2,0) {$v_2$};
 \node[below=2pt] at (10,0) {$v_{10}$};
 \node[black!60,rotate=24.5,font=\small] at (2.2,3.65) {$\ell=k$};
 \node[black!60,rotate=-24.5,font=\small] at (9.7,3.75) {$\ell=D-k$};
 \node[mx,label={[font=\small]right:maxima}] at (0.3,5.6) {};
 \node[mn,label={[font=\small]right:minima}] at (0.3,4.5) {};
\end{tikzpicture}
\caption{A spinal tree with spine $P=(v_0,\dots,v_{12})$ (thick). The pendant paths are drawn vertically; condition~\eqref{eq:fit} says that each of them stays inside the shaded region, whose boundary is $\ell=\min\{k,D-k\}$. The global maxima and minima of the Fiedler vector are marked. The tips at $v_2$ and $v_{10}$ tie with the endpoints, exactly as predicted by \cref{thm:B}\,(iii), and every maximum--minimum pair is at distance $12$.}
\label{fig:class}
\end{figure}

In words, the trees of \cref{def:spine} are exactly the trees in which every branch fits inside the diameter. To \emph{attach a pendant path of length $\ell\ge1$ at a vertex $w$} means to add new vertices $q_1,\dots,q_\ell$ and edges $wq_1,q_1q_2,\dots,q_{\ell-1}q_\ell$. Then $w$ is the \emph{root} and $q_\ell$ the \emph{tip} of the pendant path. \Cref{lem:spinal} shows that $T$ is spinal with spine $P=(v_0,\dots,v_D)$ if and only if $T$ arises from $P$ by attaching, at each $v_k$, finitely many pendant paths whose lengths satisfy
\begin{equation}\label{eq:fit}
 \ell\le\min\{k,D-k\}.
\end{equation}
\Cref{fig:class} shows an example. We write $T=T(P;\Lc)$, where $\Lc=(\Lc_k)_{k=0}^{D}$ and $\Lc_k$ is the multiset of lengths attached at $v_k$, and $\Qc$ for the set of pendant paths of $T$; condition~\eqref{eq:fit} forces $\Lc_0=\Lc_D=\emptyset$.

\begin{introtheorem}[Diametral extrema]\label{thm:A}
Let $T$ be a spinal tree. For every Fiedler vector $u$ of $T$, every global maximum $x$ and every global minimum $y$ of $u$ satisfy $\dist_T(x,y)=\diam(T)$.
\end{introtheorem}

\Cref{thm:A} is intrinsic: it does not refer to a chosen spine. Compared with the theorem of Lederman and Steinerberger quoted above, it allows branches about twenty times longer, up to every length that keeps the spine diametral, it holds for every Fiedler vector without assuming that $\lambda_2$ is simple, and it covers every extremal pair, including ties. Their conclusion that the endpoints of a prescribed longest path carry the extrema needs, in this generality, exactly one exception. This is the content of the next two theorems, and \cref{cor:D} recovers their setting. Let $\mu_D=2-2\cos\frac{\pi}{D+1}$, the algebraic connectivity of the path with $D+1$ vertices. We say that $T(P;\Lc)$ is \emph{centrally resonant} if\phantomsection
\begin{equation*}
 D=2h \text{ is even},\qquad \Lc_k=\emptyset \text{ for } k\neq h,\qquad h\in\Lc_h. \tag{CR}\label{eq:R}
\end{equation*}
In this case $T$ is a starlike tree: every component of $T-v_h$ is a path, which we call a \emph{leg} at $v_h$; the legs are the two halves of $P$ and the pendant paths, and at least three of them have length $h$. When $\Qc\ne\emptyset$, let $k_*$ and $k^*$ be the smallest and the largest index $k$ with $\Lc_k\ne\emptyset$.

\begin{introtheorem}[Simplicity, prescribed endpoints and ties]\label{thm:B}
Let $T=T(P;\Lc)$ satisfy~\eqref{eq:fit}, with $P=(v_0,\dots,v_D)$, assume that $T$ is not centrally resonant, and let $u$ be a Fiedler vector. Then:
\begin{enumerate}[label=\textup{(\roman*)},leftmargin=*]
 \item $\lambda_2(T)$ is a simple eigenvalue, and $\lambda_2(T)\le\mu_D$.
 \item After replacing $u$ by $-u$ if necessary, $u(v_0)=\min_V u<0<\max_V u=u(v_D)$, and $u$ is strictly increasing along $P$.
 \item With this normalization, the maximum is attained exactly at $v_D$ and at the tips of the pendant paths of length $D-k^*$ rooted at $v_{k^*}$, and the minimum exactly at $v_0$ and at the tips of the pendant paths of length $k_*$ rooted at $v_{k_*}$. If $\Qc=\emptyset$, the extrema are attained only at $v_0$ and $v_D$. In particular, the extremal vertices are determined by $\Lc$ alone.
 \item If every inequality in~\eqref{eq:fit} is strict, then $v_D$ is the unique maximum and $v_0$ the unique minimum.
\end{enumerate}
\end{introtheorem}

Gernandt and Pade~\cite[Corollary~8]{GP19} located the extremal entries for caterpillars of diameter at least three \emph{under the assumption that $\lambda_2$ is simple}. A caterpillar is spinal and its pendant paths have length one, so \cref{thm:B} proves the simplicity instead of assuming it, extends the conclusion to pendant paths of every admissible length, and identifies the extremal vertices exactly. The bound~\eqref{eq:fit} in \cref{thm:B} cannot be relaxed at any vertex: \cref{prop:optimal} shows that a single pendant path of length $\min\{k,D-k\}+1$ at $v_k$ already makes~(ii) fail. In \cref{fig:class}, $k_*=2$ and $k^*=10$, and both tie sets are nonempty.

\begin{introtheorem}[Central resonance]\label{thm:C}
Let $T=T(P;\Lc)$ satisfy~\eqref{eq:fit}. Then $\lambda_2(T)$ is a multiple eigenvalue if and only if $T$ is centrally resonant. In that case, let $m\ge3$ be the number of legs of length $h$ at $v_h$, counting the two halves of $P$, and label them $A_1,\dots,A_m$. Then
\[
 \lambda_2(T)=2-2\cos\frac{\pi}{2h+1},\qquad \dim\ker\bigl(L-\lambda_2I\bigr)=m-1,
\]
and the Fiedler vectors are exactly the nonzero vectors $u$ of the form
\begin{equation}\label{eq:star-eigenspace}
\begin{gathered}
 u(v_h)=0,\qquad u=0 \text{ on every leg of length }<h,\\
 u(w)=c_j\,\frac{\sin(s\theta_h)}{\sin(h\theta_h)}\quad\text{for } w\in A_j \text{ with } \dist(w,v_h)=s,
\end{gathered}
\end{equation}
where $\theta_h=\pi/(2h+1)$ and $c_1+\dots+c_m=0$. Every global maximum and every global minimum of such a $u$ is the tip of a leg of length $h$, and every maximum--minimum pair is at distance $D$.
\end{introtheorem}

\Cref{thm:C} is where the specified spine can fail to carry the extrema. In the star $K_{1,3}$, viewed as a path of length two with a pendant edge at its center, the vector equal to $0$ at the center and to $(1,1,-2)$ at the leaves is a Fiedler vector whose minimum lies off the chosen spine (\cref{ex:K13}). The eigenspace formula itself is an instance of the classical description of Fiedler vectors of trees that vanish at a vertex~\cite{Fie75b,Mer87,KNS96}; what \cref{thm:C} adds is that, among trees satisfying~\eqref{eq:fit}, this is the only way in which $\lambda_2$ can be multiple.

\begin{introcorollary}[The bound suggested by Lederman and Steinerberger]\label{cor:D}
Let $P_n$ be a path with vertices $1,\dots,n$, and attach to each vertex $\kappa$ an arbitrary finite number of paths of length at most $\min\{\kappa,n-\kappa\}-1$, with no path attached where this number is not positive. Then $\lambda_2$ is simple, the endpoints of $P_n$ carry the global minimum and the global maximum of the Fiedler vector, and every maximum--minimum pair is at distance $n-1=\diam(T)$.
\end{introcorollary}

\Cref{cor:D} answers the question at the end of~\cite[\S2.5]{LS24}. In their indexing, \cref{thm:B} allows pendant paths of length up to $\min\{\kappa-1,n-\kappa\}$ at vertex $\kappa$. This bound coincides with $\min\{\kappa,n-\kappa\}-1$ when $\kappa\le n/2$ and exceeds it by one when $\kappa>n/2$, and by \cref{prop:optimal} it cannot be increased at any vertex.

The hypothesis of \cref{thm:A} cannot be weakened to all branching vertices lying on some path, even though this weaker condition is exactly the setting of~\cite[Corollary~2]{LS24} without a length restriction.

\begin{introproposition}[A rose tree]\label{prop:E}
Let $\mathcal R$ be the tree with twelve vertices obtained from a path $a_3a_2a_1\,o\,b_1b_2b_3$ by joining $o$ to the center $z$ of a star with four leaves. Both branching vertices of $\mathcal R$ lie on a common path, $\lambda_2(\mathcal R)$ is simple, and the maximum of the Fiedler vector is attained at $a_3$ and $b_3$ while its minimum is attained at the four leaves of the star. These are at distance $5<6=\diam(\mathcal R)$.
\end{introproposition}

The tree $\mathcal R$ is the rose tree $\mathcal R(3,3,4)$ of Lefèvre, whose enumeration shows that it is the smallest tree violating the longest path hypothesis~\cite{Lef13}. \Cref{prop:E} provides a proof by hand and an exact certificate for this example. An independent exhaustive run over all $1\,346\,023$ trees with at most twenty vertices (\cref{sec:beyond}) reproduces Lefèvre's counts, confirms that none of the $731\,291$ spinal trees violates \cref{thm:A}, and shows that $21\,740$ of the $31\,246$ violating trees have all their branching vertices on a common path.

\subsection{Method of proof}\label{subsec:method}

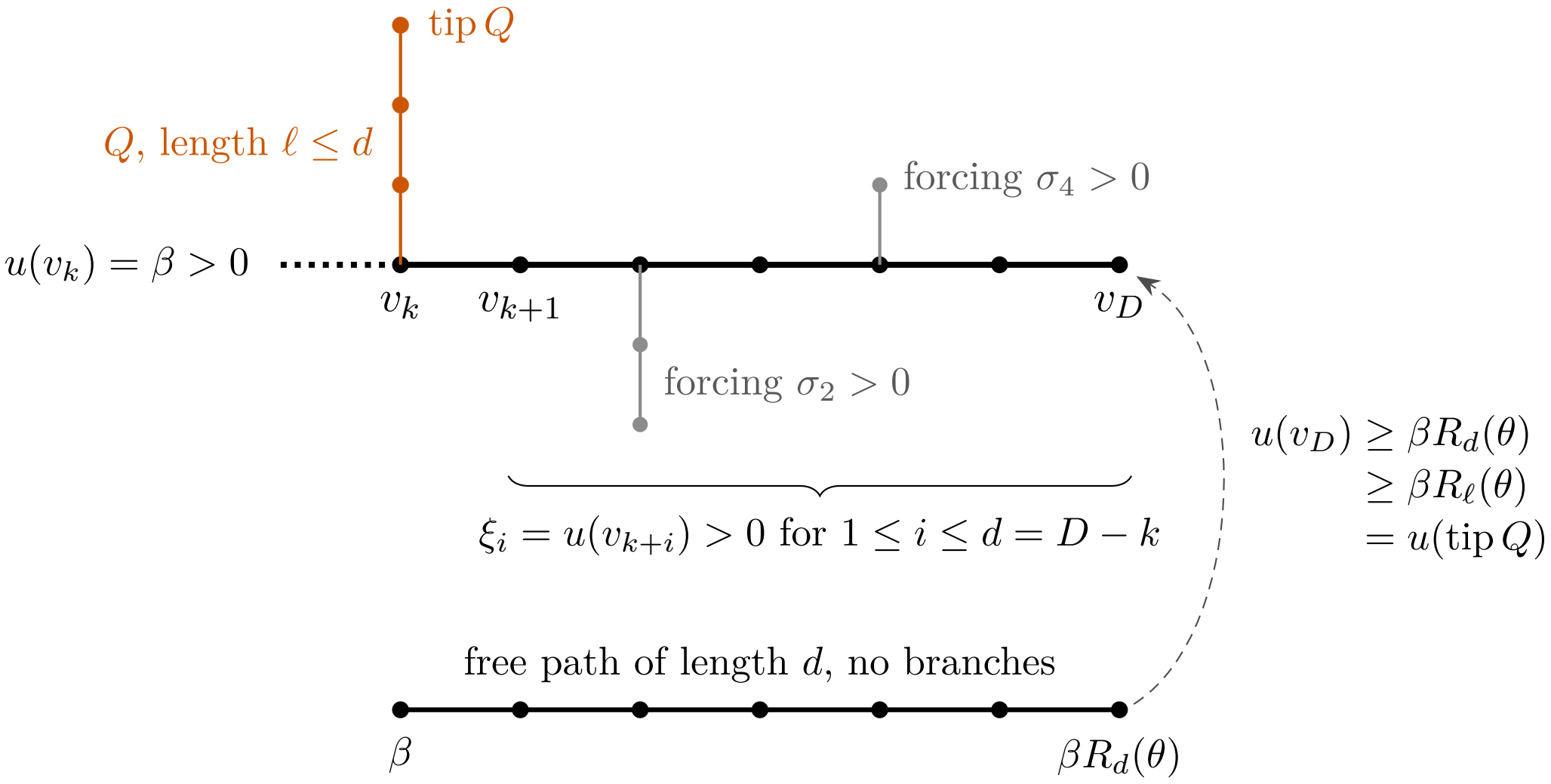
\begin{figure}[t]
\centering
\begin{tikzpicture}[x=1.05cm,y=1cm,
  vtx/.style={circle,fill=black,inner sep=0pt,minimum size=4.2pt},
  qvx/.style={circle,fill=maxcol,inner sep=0pt,minimum size=4.2pt},
  gvx/.style={circle,fill=black!45,inner sep=0pt,minimum size=3.8pt}]
 \draw[line width=1.5pt,dotted] (-1,0) -- (0,0);
 \draw[line width=1.5pt] (0,0) -- (6,0);
 \foreach \i in {0,...,6} \node[vtx] at (\i,0) {};
 \node[below=3pt] at (0,0) {$v_k$};
 \node[below=3pt] at (1,0) {$v_{k+1}$};
 \node[below=3pt] at (6,0) {$v_D$};
 \node[left=4pt,font=\small] at (-1,0) {$u(v_k)=\beta>0$};
 \draw[thick,maxcol] (0,0) -- (0,2.1);
 \foreach \y in {0.7,1.4,2.1} \node[qvx] at (0,\y) {};
 \node[left=3pt,font=\small,maxcol] at (0,1.05) {$Q$, length $\ell\le d$};
 \node[right=3pt,font=\small,maxcol] at (0,2.1) {$\tip Q$};
 \draw[black!45,thick] (2,0) -- (2,-1.4); \node[gvx] at (2,-0.7) {}; \node[gvx] at (2,-1.4) {};
 \draw[black!45,thick] (4,0) -- (4,0.7); \node[gvx] at (4,0.7) {};
 \node[right=2pt,font=\small,black!65] at (2,-1.05) {forcing $\sigma_{2}>0$};
 \node[right=2pt,font=\small,black!65] at (4,0.75) {forcing $\sigma_{4}>0$};
 \draw[decorate,decoration={brace,amplitude=5pt,mirror}] (0.9,-1.85) -- (6.1,-1.85)
   node[midway,below=6pt,font=\small] {$\xi_i=u(v_{k+i})>0$ for $1\le i\le d=D-k$};
 \begin{scope}[yshift=-3.9cm]
  \draw[line width=1.2pt] (0,0) -- (6,0);
  \foreach \i in {0,...,6} \node[vtx] at (\i,0) {};
  \node[below=3pt,font=\small] at (0,0) {$\beta$};
  \node[below=3pt,font=\small] at (6,0) {$\beta R_d(\theta)$};
  \node[above=3pt,font=\small] at (3,0) {free path of length $d$, no branches};
 \end{scope}
 \draw[densely dashed,-{Stealth[length=6pt]},black!70] (6.12,-3.85) .. controls (7.1,-3.2) and (7.1,-0.7) .. (6.14,-0.1);
 \node[right=2pt,font=\small,align=left] at (6.9,-1.95) {$u(v_D)\ge\beta R_d(\theta)$\\[1pt]$\phantom{u(v_D)}\ge\beta R_\ell(\theta)$\\[1pt]$\phantom{u(v_D)}=u(\tip Q)$};
\end{tikzpicture}
\caption{The terminal comparison of \cref{lem:terminal}. A pendant path rooted at $v_{k+i}$ contributes a positive forcing term $\sigma_i$ to the equations on the segment; see~\eqref{eq:terminal-system}. Positivity on $v_{k+1},\dots,v_D$ first places $\lambda$ below the grounded ground state of the segment. The positive resolvent then shows that the pendant paths in the open segment can only raise $u(v_D)$ above the value $\beta R_d(\theta)$ reached by the free path. Finally, $R_d\ge R_\ell$ for every pendant path $Q$ of length $\ell\le d$ rooted at $v_k$, so $u(v_D)\ge u(\tip Q)$.}
\label{fig:mechanism}
\end{figure}

The proof is elementary and uses no hitting-time estimates. It works with \emph{grounded} matrices: the Laplacian of a path restricted to all its vertices but the first one, which is the path with a Dirichlet condition at the first vertex and a Neumann condition at the last one (\cref{subsec:grounded}). Four ingredients are combined.
\begin{enumerate}[label=(\arabic*),leftmargin=*]
 \item \emph{A Rayleigh bound with equality cases} (\cref{lem:rayleigh}). Extending the eigenvector of the path $P$ for $\mu_D$ constantly along every pendant path gives $\lambda_2\le\mu_D$. This inequality holds for all trees of diameter $D$~\cite[Corollary~4.4]{GMS90}; the new point is that an exact variance identity identifies the equality cases, and hence every configuration in which a pendant path can resonate with $\lambda_2$.
 \item \emph{Closed-form responses of pendant paths} (\cref{lem:response}). Below the smallest eigenvalue of the grounded matrix of a pendant path, the values of an eigenvector on the path are a cosine profile determined by the root. They keep the root's sign and grow toward the tip by a factor that increases with the length.
 \item \emph{Pole exclusion by positivity} (\cref{lem:terminal}). Let $v_k$ be a spine vertex with $u(v_k)>0$. The segment $v_k,\dots,v_D$ may be longer than $D/2$, and then the bound $\lambda_2\le\mu_D$ says nothing about the spectrum of that segment grounded at $v_k$. Pairing the equation on the segment with the positive eigenvector for the smallest eigenvalue of its grounded matrix shows that positivity of $u$ there forces $\lambda_2$ below that spectrum. Only after this is the resolvent, which then has positive entries, used to compare $u(v_D)$ with the tips rooted at $v_k$ (\cref{fig:mechanism}). A comparison of this type appears in~\cite[Proposition~19]{GP19} under an additional restriction relating the eigenvalue to the length of the path; for spinal trees the positivity argument makes such a restriction unnecessary.
 \item \emph{Equality cases and the resonance} (\cref{prop:ties,sec:resonance}). Tracking equality in each comparison gives the exact tie sets; a second use of the grounded system shows that they depend on $\Lc$ alone. The single resonant configuration is solved explicitly.
\end{enumerate}

\subsection{Organization}\label{subsec:organization}
\Cref{sec:prelim} characterizes spinal trees and collects facts on grounded paths. \Cref{sec:rayleigh} proves the Rayleigh bound with its equality cases, and \cref{sec:pendant} solves the pendant paths. \Cref{sec:nonresonant} treats the nonresonant case and proves \cref{thm:B}, \cref{sec:resonance} treats the central resonance and completes the proofs of \cref{thm:A,thm:C}, and \cref{sec:LS} proves \cref{cor:D}. \Cref{sec:beyond} proves \cref{prop:E} and reports the computations. \Cref{sec:remarks} contains concluding remarks and open questions.

\section{Preliminaries}\label{sec:prelim}

Three tools are used throughout: the description of spinal trees as paths with pendant paths (\cref{subsec:spinal}), the spectral facts on grounded paths (\cref{subsec:grounded}), and Fiedler's nodal connectivity theorem (\cref{subsec:nodal}).

\subsection{Spinal trees}\label{subsec:spinal}

The following lemma justifies the reduction, announced in \cref{subsec:results}, of \cref{thm:A} to the trees $T(P;\Lc)$ satisfying~\eqref{eq:fit}.

\begin{lemma}\label{lem:spinal}
Let $P=(v_0,\dots,v_D)$ be a path with $D\ge1$.
\begin{enumerate}[label=\textup{(\alph*)},leftmargin=*]
 \item If $T$ is obtained from $P$ by attaching at each $v_k$ finitely many pendant paths whose lengths satisfy~\eqref{eq:fit}, then $\diam(T)=D$ and $P$ is a spine of $T$.
 \item Conversely, if $P$ is a spine of a tree $T$, then every connected component of $T-V(P)$ is a pendant path rooted at a single vertex $v_k$ of $P$, and its length satisfies~\eqref{eq:fit}.
\end{enumerate}
\end{lemma}

\begin{proof}
(a) Every vertex off $P$ has degree at most two, so the branching vertices lie on $P$. For a vertex $w$ write $r(w)$ for the index of the spine vertex closest to $w$ and $\delta(w)=\dist(w,v_{r(w)})$; by~\eqref{eq:fit}, $\delta(w)\le\min\{r(w),D-r(w)\}$. Let $w,w'$ be two vertices with $r(w)\le r(w')$. If they lie on distinct pendant paths at the same root $v_k$, or on the same one, then $\dist(w,w')\le 2\min\{k,D-k\}\le D$. Otherwise the path between them passes through $v_{r(w)}$ and $v_{r(w')}$, and
\[
 \dist(w,w')=\delta(w)+\bigl(r(w')-r(w)\bigr)+\delta(w')\le r(w)+\bigl(r(w')-r(w)\bigr)+\bigl(D-r(w')\bigr)=D.
\]
Since $\dist(v_0,v_D)=D$, we get $\diam(T)=D$, and $P$ is diametral.

(b) Let $C$ be a component of $T-V(P)$. Since $T$ is a tree, $C$ is joined to $P$ by exactly one edge $v_kw$. No vertex of $C$ is a branching vertex, so every vertex of $C$ has at most two neighbors in $T$; $w$ has the neighbor $v_k$ outside $C$, hence at most one neighbor in $C$. A tree with maximum degree two is a path, and $w$ is one of its endpoints. So $C$ is a pendant path rooted at $v_k$. If its length is $\ell$, its tip is at distance $k+\ell$ from $v_0$ and $D-k+\ell$ from $v_D$, and both are at most $\diam(T)=D$. This is~\eqref{eq:fit}.
\end{proof}

By \cref{lem:spinal}, \cref{thm:A} is a statement about the trees $T(P;\Lc)$ satisfying~\eqref{eq:fit}, and we fix such a tree from now on. We write $\Qc$ for the set of its pendant paths and, for $Q\in\Qc$, $\ell(Q)$ for its length, $r(Q)$ for the index of its root and $q_1,\dots,q_{\ell(Q)}$ for its vertices, with $\dist(q_s,v_{r(Q)})=s$. We set $q_0=v_{r(Q)}$ and $\tip(Q)=q_{\ell(Q)}$.

\subsection{Grounded paths}\label{subsec:grounded}

The values of an eigenvector on a pendant path, and on the end of the spine, are governed by the following matrices. For $\ell\ge1$ let $B_\ell$ be the $\ell\times\ell$ matrix obtained from the Laplacian of a path with $\ell+1$ vertices by deleting the row and the column of one endpoint. Thus $B_1=(1)$ and, for $\ell\ge2$,
\[
 B_\ell=\begin{pmatrix}
 2&-1&&&\\
 -1&2&-1&&\\
 &\ddots&\ddots&\ddots&\\
 &&-1&2&-1\\
 &&&-1&1
 \end{pmatrix}.
\]
If a pendant path of length $\ell$ is attached at $w$, the principal submatrix of $L$ on its vertices is exactly $B_\ell$; we call it the \emph{grounded matrix} of the pendant path, and its spectrum $\spec(B_\ell)$, the set of its eigenvalues, the \emph{grounded spectrum}. It is the Laplacian of the path with a Dirichlet condition at the root and a Neumann condition at the tip. Set
\begin{equation}\label{eq:mu-nu}
 \mu_D=2-2\cos\frac{\pi}{D+1}\quad(D\ge1),\qquad \nu_\ell=2-2\cos\frac{\pi}{2\ell+1}\quad(\ell\ge1).
\end{equation}
Then $\nu_\ell$ is strictly decreasing in $\ell$ and $\nu_h=\mu_{2h}$. Recall that the Laplacian of the path $(v_0,\dots,v_D)$ has eigenvalues $2-2\cos\frac{j\pi}{D+1}$, $0\le j\le D$, and that
\begin{equation}\label{eq:path-mode}
 p_k=\cos\Bigl(\bigl(k+\tfrac12\bigr)\frac{\pi}{D+1}\Bigr),\qquad 0\le k\le D,
\end{equation}
is an eigenvector for $\mu_D$; see, for instance,~\cite{BH12}. Since $\mu_D\ne0$ and the constant vector is an eigenvector for $0$, the vector $p$ is orthogonal to it, that is $\sum_kp_k=0$.

\begin{lemma}\label{lem:grounded}
Let $\ell\ge1$.
\begin{enumerate}[label=\textup{(\alph*)},leftmargin=*]
 \item The eigenvalues of $B_\ell$ are $2-2\cos\frac{(2j-1)\pi}{2\ell+1}$, $1\le j\le\ell$. In particular $\nu_\ell=\min\spec(B_\ell)$ is simple, with the positive eigenvector $\bigl(\sin\frac{s\pi}{2\ell+1}\bigr)_{s=1}^{\ell}$.
 \item If $\lambda<\nu_\ell$, then every entry of $(B_\ell-\lambda I)^{-1}$ is strictly positive.
\end{enumerate}
\end{lemma}

\begin{proof}
(a) A vector $\tau=(\tau_1,\dots,\tau_\ell)$ satisfies $B_\ell\tau=\lambda\tau$ if and only if $2\tau_s-\tau_{s-1}-\tau_{s+1}=\lambda\tau_s$ for $1\le s\le\ell$, with the conventions $\tau_0=0$ and $\tau_{\ell+1}=\tau_\ell$. For $\lambda=2-2\cos\vartheta$, the vector $\tau_s=\sin(s\vartheta)$ satisfies the recurrence, because $\sin((s-1)\vartheta)+\sin((s+1)\vartheta)=2\cos\vartheta\sin(s\vartheta)$, and $\tau_0=0$; the remaining condition $\tau_{\ell+1}=\tau_\ell$ reads $2\cos\bigl((\ell+\frac12)\vartheta\bigr)\sin\frac\vartheta2=0$. The angles $\vartheta=\frac{(2j-1)\pi}{2\ell+1}$, $1\le j\le\ell$, lie in $(0,\pi)$, so $\tau_1=\sin\vartheta\ne0$, and they give $\ell$ distinct eigenvalues of the $\ell\times\ell$ matrix $B_\ell$, hence all of them, each simple. For $j=1$ we have $0<s\vartheta<\pi/2$ for $1\le s\le\ell$, so the eigenvector is positive.

(b) Write $B_\ell=2I-N_\ell$, where $N_\ell$ is the adjacency matrix of the path on $\ell$ vertices plus a diagonal entry $1$ at the last vertex. The matrix $N_\ell$ is nonnegative and irreducible. By~(a), the positive vector $\bigl(\sin\frac{s\pi}{2\ell+1}\bigr)_s$ is an eigenvector of $N_\ell$ for $2-\nu_\ell$; since a nonnegative irreducible matrix has a positive eigenvector only for its spectral radius~\cite[Chapter~8]{HJ12}, the spectral radius of $N_\ell$ is $2-\nu_\ell$. If $\lambda<\nu_\ell$, then $2-\lambda>2-\nu_\ell>0$, and
\[
 (B_\ell-\lambda I)^{-1}=\frac1{2-\lambda}\sum_{i=0}^{\infty}\Bigl(\frac{N_\ell}{2-\lambda}\Bigr)^i,
\]
a convergent series of nonnegative matrices. By irreducibility, for every pair of indices some power of $N_\ell$ has a positive entry at that pair.
\end{proof}

\subsection{Nodal connectivity}\label{subsec:nodal}

For a connected graph $G$, a Fiedler vector is defined as for trees: a nonzero real vector in the eigenspace of the second smallest eigenvalue of its Laplacian. We use the following classical theorem of Fiedler~\cite{Fie75a}: if $u$ is an eigenvector for the algebraic connectivity of a connected graph and $\varepsilon\ge0$, then $\{u\ge-\varepsilon\}$ induces a connected subgraph. The case $\varepsilon=0$, applied to $u$ and to $-u$, gives the following statement; see also~\cite{LS24} and~\cite[Lemma~7]{GP19} for its use on trees.

\begin{lemma}[Fiedler]\label{lem:fiedler}
Let $u$ be a Fiedler vector of a connected graph $G$. Then the vertex sets $\{u\ge0\}$ and $\{u\le0\}$ induce connected subgraphs of $G$.
\end{lemma}

\section{A Rayleigh bound and its equality cases}\label{sec:rayleigh}

The algebraic connectivity $\mu_D$ of the spine bounds $\lambda_2$ from above, and the equality cases of this bound determine, in \cref{sec:pendant}, which pendant paths can \emph{resonate} with $\lambda_2$, that is, have $\lambda_2$ equal to the smallest eigenvalue of their grounded matrix. Two classical facts enter: the Rayleigh principle $\lambda_2(T)=\min\{\ip{\Phi}{L\Phi}/\norm{\Phi}^2: \Phi\ne0,\ \ip{\Phi}{\one}=0\}$, and Cauchy interlacing: if $M$ is a real symmetric matrix and $M'$ is obtained from $M$ by deleting one row and the corresponding column, then $\min\spec(M')\le\lambda_2(M)$, where $\lambda_2(M)$ is the second smallest eigenvalue of $M$, counted with multiplicity~\cite[Chapter~4]{HJ12}.

\begin{lemma}\label{lem:rayleigh}
Let $T=T(P;\Lc)$ satisfy~\eqref{eq:fit}. Then $\lambda_2(T)\le\mu_D$. Equality holds if and only if either $\Qc=\emptyset$, or $D$ is even and every pendant path is rooted at $v_{D/2}$.
\end{lemma}

\begin{proof}
Let $F$ be the extension of the vector $p$ of~\eqref{eq:path-mode} that is constant on every pendant path: $F(q_s)=p_{r(Q)}$ for $Q\in\Qc$ and $1\le s\le\ell(Q)$. Let $\bar F=|V|^{-1}\sum_VF$ and $S=\sum_{k=0}^{D}p_k^2>0$. Every edge off $P$ joins two vertices with the same value of $F$, so only the edges of $P$ contribute to $\ip{F}{LF}$, and $\ip{F}{LF}=\sum_{k=0}^{D-1}(p_k-p_{k+1})^2=\ip{p}{L_Pp}=\mu_DS$, where $L_P$ is the Laplacian of the path $P$. On $P$ we have $\sum_{k}(p_k-\bar F)^2=S-2\bar F\sum_kp_k+(D+1)\bar F^2=S+(D+1)\bar F^2$, and every vertex of a pendant path $Q$ contributes $(p_{r(Q)}-\bar F)^2$. Hence
\begin{equation}\label{eq:variance}
 \norm{F-\bar F\one}^2=S+(D+1)\bar F^2+\sum_{Q\in\Qc}\ell(Q)\bigl(p_{r(Q)}-\bar F\bigr)^2\ \ge\ S.
\end{equation}
The vector $F-\bar F\one$ is orthogonal to $\one$, it is nonzero because its norm is at least $S>0$, and $L(F-\bar F\one)=LF$. By the Rayleigh principle,
\[
 \lambda_2(T)\le\frac{\ip{F}{LF}}{\norm{F-\bar F\one}^2}\le\frac{\mu_DS}{S}=\mu_D .
\]

Assume $\lambda_2(T)=\mu_D$. Then both inequalities are equalities, so $\bar F=0$ and $p_{r(Q)}=0$ for every $Q\in\Qc$. Now $p_k=0$ if and only if $(k+\frac12)\frac{\pi}{D+1}=\frac\pi2$, that is $k=D/2$. Hence either $\Qc=\emptyset$, or $D$ is even and all pendant paths are rooted at $v_{D/2}$.

Conversely, if $\Qc=\emptyset$ then $T=P$ and $\lambda_2=\mu_D$. Let $D=2h$ and let every pendant path be rooted at $v_h$. Deleting the row and column of $v_h$ from $L$ leaves a direct sum of grounded matrices, one matrix $B_\ell$ for each leg of length $\ell$ at $v_h$: two legs have length $h$ (the halves of $P$) and the others have length at most $h$ by~\eqref{eq:fit}. Its smallest eigenvalue is $\nu_h=\mu_D$, because $\nu_\ell$ decreases in $\ell$. By Cauchy interlacing, $\lambda_2(T)\ge\nu_h=\mu_D$.
\end{proof}

\begin{remark}\label{rem:GMS}
The inequality $\lambda_2(T)\le\mu_{\diam(T)}$ holds for every tree; it is~\cite[Corollary~4.4]{GMS90}, proved there by interlacing as pendant vertices are added. The trees of fixed diameter with maximal algebraic connectivity were studied in~\cite{AMLR16}; for odd diameter the path is the only maximizer. \Cref{lem:rayleigh} is the version that we need: its equality case pinpoints, inside the class~\eqref{eq:fit}, every configuration in which $\lambda_2$ can reach the grounded spectrum of a pendant path (\cref{lem:nonresonance}).
\end{remark}

\section{Pendant paths}\label{sec:pendant}

On each pendant path the eigenvalue equations have a closed-form solution (\cref{lem:response}), and \cref{lem:rayleigh} locates the only configuration in which this solution breaks down (\cref{lem:nonresonance}). Let $T=T(P;\Lc)$ satisfy~\eqref{eq:fit}. Since $0<\lambda_2\le\mu_D<4$ by \cref{lem:rayleigh}, we can write
\begin{equation}\label{eq:theta}
 \lambda=\lambda_2(T)=2-2\cos\theta,\qquad 0<\theta\le\frac{\pi}{D+1}.
\end{equation}
Note that $\lambda<\nu_\ell$ if and only if $(\ell+\frac12)\theta<\frac\pi2$. For $\ell\ge0$ and $(\ell+\frac12)\theta<\frac\pi2$ we define the \emph{tip multiplier}
\begin{equation}\label{eq:tip}
 R_\ell(\theta)=\frac{\cos(\theta/2)}{\cos\bigl((\ell+\frac12)\theta\bigr)},
\end{equation}
so that $R_0=1$. Since the cosine is positive and strictly decreasing on $(0,\pi/2)$, $R_\ell(\theta)$ is positive and strictly increasing in $\ell$ as long as $(\ell+\frac12)\theta<\frac\pi2$.

\begin{lemma}[Pendant responses]\label{lem:response}
Let $\ell\ge1$ and $\beta\in\R$, and assume $\lambda<\nu_\ell$. The unique solution $\psi\in\R^\ell$ of $(B_\ell-\lambda I)\psi=\beta\,e_1$, where $e_1$ is the first coordinate vector, is
\begin{equation}\label{eq:response}
 \psi_s=\beta\,\frac{\cos\bigl((\ell+\frac12-s)\theta\bigr)}{\cos\bigl((\ell+\frac12)\theta\bigr)},\qquad 1\le s\le\ell ;
\end{equation}
we also set $\psi_0=\beta$, which is the value of the right-hand side at $s=0$. The values $\psi_s$ have the sign of $\beta$, vanish identically if $\beta=0$, and for $\beta\ne0$ their absolute values increase strictly from $\psi_0$ to $\psi_\ell=R_\ell(\theta)\,\beta$. In particular, if $u\in\ker(L-\lambda I)$ and $Q\in\Qc$ has length $\ell$, then $u(q_s)=\psi_s$ with $\beta=u(q_0)$.
\end{lemma}

\begin{proof}
Since $\lambda<\nu_\ell$, every eigenvalue of $B_\ell-\lambda I$ is positive, so the matrix is invertible and $\psi$ is unique. The right-hand side of~\eqref{eq:response}, extended to $0\le s\le\ell+1$, satisfies the interior recurrence $2\psi_s-\psi_{s-1}-\psi_{s+1}=\lambda\psi_s$ because $\cos(\alpha-\theta)+\cos(\alpha+\theta)=2\cos\theta\cos\alpha$, satisfies the tip condition $\psi_{\ell+1}=\psi_\ell$ because both arguments become $\pm\theta/2$, and equals $\beta$ at $s=0$; these are exactly the equations $(B_\ell-\lambda I)\psi=\beta\,e_1$. All arguments $(\ell+\frac12-s)\theta$ with $0\le s\le\ell$ lie in $[\theta/2,(\ell+\frac12)\theta]\subset(0,\pi/2)$, where the cosine is positive and decreasing; this gives the statements on signs and monotonicity, and the value at $s=\ell$ is $R_\ell(\theta)\beta$ by~\eqref{eq:tip}. Finally, the eigenvalue equations of $L$ at $q_1,\dots,q_\ell$ read $(B_\ell-\lambda I)\psi=u(q_0)\,e_1$ with $\psi_s=u(q_s)$.
\end{proof}

\begin{lemma}[Exhaustion of resonances]\label{lem:nonresonance}
Every $Q\in\Qc$ satisfies $\lambda\le\nu_{\ell(Q)}$. Equality holds for some $Q$ if and only if $T$ is centrally resonant, and then exactly for the pendant paths of length $D/2$.
\end{lemma}

\begin{proof}
By~\eqref{eq:fit}, $2\ell(Q)+1\le D+1$, so $\lambda\le\mu_D\le\nu_{\ell(Q)}$. Equality forces $\lambda=\mu_D$ and $2\ell(Q)=D$. Then $Q$ is rooted at $v_{D/2}$, since~\eqref{eq:fit} gives $D/2=\ell(Q)\le\min\{r(Q),D-r(Q)\}$, which forces $r(Q)=D/2$; and \cref{lem:rayleigh} puts every pendant path at $v_{D/2}$. This is~\eqref{eq:R}. Conversely, under~\eqref{eq:R}, \cref{lem:rayleigh} gives $\lambda=\mu_D=\nu_h$ with $h=D/2$, and $\nu_\ell>\nu_h$ for $\ell<h$.
\end{proof}

\section{The nonresonant case}\label{sec:nonresonant}

Outside the central resonance, $\lambda_2$ is simple and a Fiedler vector is monotone along the spine (\cref{lem:spine}). Comparing the end of the spine with the pendant paths (\cref{lem:terminal,prop:ties}) then proves \cref{thm:B} and the nonresonant case of \cref{thm:A}, and \cref{prop:optimal} shows that the length bound is optimal. Throughout, $T=T(P;\Lc)$ satisfies~\eqref{eq:fit} and is not centrally resonant. By \cref{lem:nonresonance}, $\lambda<\nu_{\ell(Q)}$ for every $Q\in\Qc$, so \cref{lem:response} applies to every pendant path.

\begin{lemma}[Structure along the spine]\label{lem:spine}
The eigenvalue $\lambda=\lambda_2(T)$ is simple. Every Fiedler vector $u$ satisfies $u(v_0)\neq0\neq u(v_D)$, and $u(v_0)$, $u(v_D)$ have opposite signs. If $u(v_0)<0$, then $u$ is strictly increasing along $P$; the negative values of $u$ on $P$ occur on an initial segment $v_0,\dots,v_i$, the positive ones on a final segment $v_j,\dots,v_D$, and $j-i\in\{1,2\}$, so at most one vertex of $P$ has $u=0$.
\end{lemma}

\begin{proof}
\emph{Simplicity.} By \cref{lem:response}, an eigenvector $u$ for $\lambda$ is determined by its restriction to $P$. On $P$ it satisfies the equations
\[
 \bigl(\deg(v_k)-\lambda\bigr)u(v_k)-u(v_{k-1})-u(v_{k+1})-\sum_{Q:\,r(Q)=k}u(q_1)=0,\qquad 0\le k\le D,
\]
with $u(v_{-1})=u(v_{D+1})=0$, and by~\eqref{eq:response} with $s=1$ each $u(q_1)=u(v_k)\cos((\ell(Q)-\frac12)\theta)/\cos((\ell(Q)+\frac12)\theta)$ is a fixed multiple of $u(v_k)$. These are the equations of a real tridiagonal matrix whose off-diagonal entries all equal $-1$. The equation at $v_0$ determines $u(v_1)$ from $u(v_0)$, and the equation at $v_k$ determines $u(v_{k+1})$ from $u(v_{k-1})$ and $u(v_k)$. Hence the solution space has dimension at most one, and $u(v_0)=0$ forces $u=0$. Running the recurrence from $v_D$ shows $u(v_D)\ne0$ as well, and the same recurrence shows that two adjacent vertices of $P$ cannot both have $u=0$.

\emph{Signs.} Let $u$ be a Fiedler vector. It takes both signs, and by \cref{lem:response} each pendant path carries the sign of its root, so both signs already occur on $P$. If $u(v_0)$ and $u(v_D)$ had the same sign, say positive, then some $v_k$ with $0<k<D$ would satisfy $u(v_k)<0$; the vertices $v_0$ and $v_D$ would belong to $\{u\ge0\}$, but the unique path between them would pass through $v_k\notin\{u\ge0\}$, so $\{u\ge0\}$ would not induce a connected subgraph, contradicting \cref{lem:fiedler}. If both were negative, the same argument applies to $\{u\le0\}$. Assume $u(v_0)<0<u(v_D)$. By \cref{lem:fiedler}, $\{u\le0\}$ and $\{u\ge0\}$ induce subtrees, and a subtree meets $P$ in a subpath: if it contains two vertices of $P$, it contains the unique path of $T$ between them, which is the subpath of $P$ joining them. Therefore $\{u\le0\}\cap P$ is an initial segment and $\{u\ge0\}\cap P$ a final one; their intersection consists of the zeros of $u$ on $P$, which form a segment without two adjacent vertices, so it has at most one vertex.

\emph{Monotonicity.} Fix $0\le i<D$ and delete the edge $v_iv_{i+1}$. Let $C_-$ and $C_+$ be the components containing $v_i$ and $v_{i+1}$. Since $(Lu)(w)=\sum_{w'\sim w}\bigl(u(w)-u(w')\bigr)$, summing $Lu=\lambda u$ over $C_-$ makes the contributions of the edges inside $C_-$ cancel in pairs, and only the edge $v_iv_{i+1}$ remains:
\[
 u(v_i)-u(v_{i+1})=\lambda\sum_{w\in C_-}u(w).
\]
The component $C_-$ consists of $v_0,\dots,v_i$ and the pendant paths rooted at them. If $u(v_i)\le0$, then $u\le0$ on $v_0,\dots,v_i$ by the sign structure just proved and, by \cref{lem:response}, on their pendant paths, with $u(v_0)<0$. The right-hand side is then negative. If $u(v_i)>0$, then $u>0$ on $v_{i+1},\dots,v_D$ and on their pendant paths, so summing over $C_+$ gives $u(v_{i+1})-u(v_i)=\lambda\sum_{C_+}u>0$.
\end{proof}

From now on we normalize $u(v_0)<0<u(v_D)$. The next lemma is the core of the argument. Its first step has to come before any inversion: a positive terminal segment can be longer than $D/2$, so \cref{lem:rayleigh} alone does not place $\lambda$ below its grounded spectrum.

\begin{lemma}[Terminal comparison]\label{lem:terminal}
Let $0\le k<D$ with $\beta=u(v_k)>0$, and set $d=D-k$. Then $\lambda<\nu_d$ and
\begin{equation}\label{eq:terminal}
 u(v_D)\ge R_d(\theta)\,\beta .
\end{equation}
Equality holds if and only if no pendant path is rooted at $v_{k+1},\dots,v_{D-1}$.
\end{lemma}

\begin{proof}
Since $u(v_k)>0$, the vertex $v_k$ belongs to the final segment of positive values in \cref{lem:spine}, so the values $\xi_i=u(v_{k+i})$, $1\le i\le d$, are positive. For $1\le i<d$ the vertex $v_{k+i}$ has the two neighbors $v_{k+i\pm1}$ on $P$ and the first vertices $q_1$ of the pendant paths rooted at it, so the equation $(Lu)(v_{k+i})=\lambda\xi_i$ reads
\[
 (2-\lambda)\xi_i-\xi_{i-1}-\xi_{i+1}=\sum_{Q:\,r(Q)=k+i}\bigl(u(q_1)-\xi_i\bigr)=:\sigma_i ,
\]
with $\xi_0=\beta$; the sum is empty, and $\sigma_i=0$, if no pendant path is rooted at $v_{k+i}$. The equation at $v_D$, where no pendant path is rooted, reads $(1-\lambda)\xi_d-\xi_{d-1}=0$; put $\sigma_d=0$. Moving the term $\xi_0=\beta$ of the first equation to the right-hand side, we obtain
\begin{equation}\label{eq:terminal-system}
 (B_d-\lambda I)\xi=\beta\,e_1+\sigma .
\end{equation}
These equations hold for any sign of $\beta$. Since here $\xi_i>0$, \cref{lem:response} gives $u(q_1)=\xi_i\cos((\ell(Q)-\frac12)\theta)/\cos((\ell(Q)+\frac12)\theta)>\xi_i$, so each summand $u(q_1)-\xi_i$ is positive, so $\sigma\ge0$, and $\sigma_i>0$ exactly when some pendant path is rooted at $v_{k+i}$.

Let $\varphi>0$ be the positive eigenvector of $B_d$ for $\nu_d$ given by \cref{lem:grounded}. Since $B_d$ is symmetric, $\ip{\varphi}{(B_d-\lambda I)\xi}=\ip{(B_d-\lambda I)\varphi}{\xi}=(\nu_d-\lambda)\ip{\varphi}{\xi}$, so taking the inner product of~\eqref{eq:terminal-system} with $\varphi$ gives
\begin{equation}\label{eq:pole}
 (\nu_d-\lambda)\ip{\varphi}{\xi}=\beta\,\varphi_1+\ip{\varphi}{\sigma}>0 .
\end{equation}
As $\varphi$ and $\xi$ have positive entries, $\ip{\varphi}{\xi}>0$, and this proves $\lambda<\nu_d$, before any inverse has been used. Now \cref{lem:grounded}\,(b) gives
\[
 \xi=(B_d-\lambda I)^{-1}\beta\,e_1+(B_d-\lambda I)^{-1}\sigma\ \ge\ (B_d-\lambda I)^{-1}\beta\,e_1
\]
entrywise. By \cref{lem:response}, the vector $\zeta=(B_d-\lambda I)^{-1}\beta\,e_1$ has $\zeta_d=R_d(\theta)\beta$, which is~\eqref{eq:terminal}. Since $(B_d-\lambda I)^{-1}$ has positive entries and $\sigma\ge0$, the last coordinate of $(B_d-\lambda I)^{-1}\sigma$ vanishes if and only if $\sigma=0$, that is, if and only if no pendant path is rooted at $v_{k+1},\dots,v_{D-1}$.
\end{proof}

\begin{proposition}[Extremal vertices]\label{prop:ties}
Normalize $u(v_0)<0<u(v_D)$. Then $u(v_0)=\min_Vu$ and $u(v_D)=\max_Vu$. A vertex $w\ne v_D$ attains the maximum if and only if $w=\tip(Q)$ for some $Q\in\Qc$ with
\begin{equation}\label{eq:positive-tie}
 \ell(Q)=D-r(Q)\quad\text{and}\quad \Lc_{r(Q)+1}=\dots=\Lc_{D-1}=\emptyset ,
\end{equation}
that is, $r(Q)=k^*$ and $\ell(Q)=D-k^*$. A vertex $w\ne v_0$ attains the minimum if and only if $w=\tip(Q)$ for some $Q\in\Qc$ with
\begin{equation}\label{eq:negative-tie}
 \ell(Q)=r(Q)\quad\text{and}\quad \Lc_{1}=\dots=\Lc_{r(Q)-1}=\emptyset ,
\end{equation}
that is, $r(Q)=k_*$ and $\ell(Q)=k_*$.
\end{proposition}

\begin{proof}
By \cref{lem:spine}, $v_D$ is the largest vertex of $P$, and every other vertex of $P$ is strictly smaller. By \cref{lem:response}, a pendant path rooted at a vertex with $u\le0$ carries values $\le0$, and on a pendant path rooted at a positive vertex every value except the tip is strictly smaller than the tip. It remains to compare $u(v_D)$ with $u(\tip Q)$ when $k=r(Q)$ satisfies $u(v_k)>0$. Put $d=D-k$ and $\ell=\ell(Q)$. By~\eqref{eq:fit}, $\ell\le d$, and by \cref{lem:terminal}, $(d+\frac12)\theta<\frac\pi2$, so $R_\ell(\theta)$ and $R_d(\theta)$ are defined and
\begin{equation}\label{eq:key}
 u(v_D)\ \ge\ R_d(\theta)\,u(v_k)\ \ge\ R_\ell(\theta)\,u(v_k)=u(\tip Q).
\end{equation}
Since $R_\ell(\theta)$ is strictly increasing in $\ell$, equality in the second step holds if and only if $\ell=d$. Equality in the first step is characterized by \cref{lem:terminal}. Hence $\tip(Q)$ is a maximum if and only if $u(v_k)>0$ and~\eqref{eq:positive-tie} holds.

The sign condition is implied by~\eqref{eq:positive-tie}. Indeed, assume~\eqref{eq:positive-tie} and put $\beta=u(v_k)$ and $d=D-k=\ell(Q)$. As in the proof of \cref{lem:terminal}, the values $\xi_i=u(v_{k+i})$ satisfy~\eqref{eq:terminal-system}, now with $\sigma=0$ because no pendant path is rooted at $v_{k+1},\dots,v_{D-1}$. By \cref{lem:nonresonance}, $\lambda<\nu_{\ell(Q)}=\nu_d$, so \cref{lem:response} gives $u(v_D)=\xi_d=R_d(\theta)\,\beta$ with $R_d(\theta)>0$. As $u(v_D)>0$, also $\beta>0$.

Finally,~\eqref{eq:positive-tie} says that $Q$ is rooted at the largest index $k$ with $\Lc_k\ne\emptyset$, which is $k^*$. Applying all of this to $-u$ and to the reversed path $(v_D,\dots,v_0)$ proves the statements about the minimum.
\end{proof}

\begin{figure}[t]
\centering
\begin{tikzpicture}
\begin{axis}[width=0.92\textwidth,height=6.4cm,
  xmin=-0.4,xmax=12.4,ymin=-1.12,ymax=1.12,
  xtick={0,2,4,6,8,10,12},
  xticklabels={$v_0$,$v_2$,$v_4$,$v_6$,$v_8$,$v_{10}$,$v_{12}$},
  ytick={-1,-0.5,0,0.5,1},
  xlabel={position along $P$ (pendant paths folded toward the endpoint of their sign)},
  ylabel={$u$},
  label style={font=\small},tick label style={font=\small},
  axis lines=left,clip=false]
 \addplot[black!30,dashed,domain=-0.4:12.4] {0.9273};
 \addplot[black!30,dashed,domain=-0.4:12.4] {-1.0};
 \addplot[line width=1.4pt,black,mark=*,mark size=1.7pt] coordinates {(0,-1.0000) (1,-0.9646) (2,-0.8952) (3,-0.7246) (4,-0.5285) (5,-0.3136) (6,-0.0362) (7,0.2424) (8,0.4654) (9,0.6719) (10,0.8301) (11,0.8945) (12,0.9273)};
 \addplot[thick,mincol,mark=square*,mark size=1.6pt] coordinates {(5,-0.3136) (4,-0.3535) (3,-0.3810) (2,-0.3949)};
 \addplot[thick,mincol,mark=square*,mark size=1.6pt] coordinates {(5,-0.3136) (4,-0.3251)};
 \addplot[thick,maxcol,mark=square*,mark size=1.6pt] coordinates {(7,0.2424) (8,0.2895) (9,0.3264) (10,0.3517) (11,0.3646)};
 \addplot[thick,maxcol,mark=square*,mark size=1.6pt] coordinates {(9,0.6719) (10,0.6965)};
 \addplot[very thick,mincol,densely dashed,mark=o,mark size=2.6pt] coordinates {(2,-0.8952) (1,-0.9646) (0,-1.0000)};
 \addplot[very thick,maxcol,densely dashed,mark=o,mark size=2.6pt] coordinates {(10,0.8301) (11,0.8945) (12,0.9273)};
 \node[font=\scriptsize,anchor=west] at (axis cs:11.2,0.35) {$Q$ at $v_7$, $\ell=4$};
 \node[font=\scriptsize,anchor=north] at (axis cs:2.6,-0.42) {$Q$ at $v_5$, $\ell=3$};
 \node[font=\scriptsize,anchor=south east] at (axis cs:10.2,0.95) {tie: $Q$ at $v_{10}$, $\ell=2$};
 \node[font=\scriptsize,anchor=west] at (axis cs:0.15,-0.18) {tie: $Q$ at $v_{2}$, $\ell=2$};
 \draw[-{Stealth[length=4pt]},black!60] (axis cs:0.8,-0.26) -- (axis cs:0.95,-0.9);
\end{axis}
\end{tikzpicture}
\caption{The Fiedler vector of the tree in \cref{fig:class}, normalized by $\max_V|u|=1$ (here $\lambda_2\approx0.03535$). The black curve is $u$ along $P$. A pendant path rooted at $v_k$ is drawn with its vertex $q_s$ at abscissa $k+s$ if $u(v_k)>0$ and $k-s$ if $u(v_k)<0$. Every such profile lies between the spine curve and the axis (\cref{rem:pointwise}); the two dashed profiles coincide with the spine, which is the tie mechanism of \cref{prop:ties}.}
\label{fig:profile}
\end{figure}
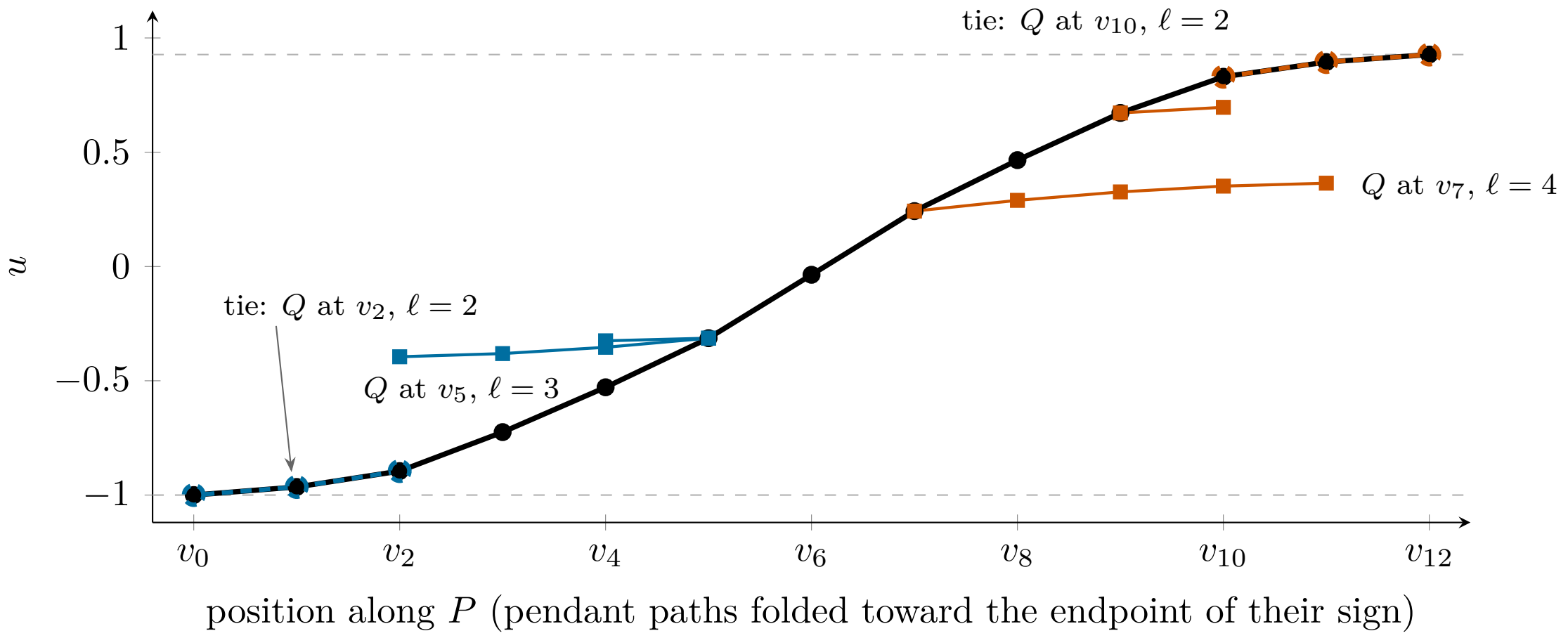

The comparison holds pointwise along the pendant path, not only at the tip. This is the content of \cref{fig:profile}.

\begin{remark}[Pointwise domination]\label{rem:pointwise}
Let $Q\in\Qc$ have length $\ell$ and root $v_k$ with $\beta=u(v_k)>0$, and put $d=D-k$. Then $u(q_s)\le u(v_{k+s})$ for $1\le s\le\ell$, with equality for some $s$ if and only if it holds for all $s$, if and only if~\eqref{eq:positive-tie} holds. Indeed, with the notation of the proof of \cref{lem:terminal} for this $k$, $u(v_{k+s})=\xi_s\ge\zeta_s=\beta\,\frac{\cos((d+\frac12-s)\theta)}{\cos((d+\frac12)\theta)}$, and, by the subtraction formula $\cos(\alpha-s\theta)=\cos\alpha\cos(s\theta)+\sin\alpha\sin(s\theta)$, for fixed $s\ge1$ the function
\[
 \ell'\longmapsto\frac{\cos\bigl((\ell'+\frac12-s)\theta\bigr)}{\cos\bigl((\ell'+\frac12)\theta\bigr)}=\cos(s\theta)+\sin(s\theta)\tan\bigl((\ell'+\tfrac12)\theta\bigr)
\]
is strictly increasing in $\ell'$ as long as $(\ell'+\frac12)\theta<\frac\pi2$, because $\sin(s\theta)>0$. By \cref{lem:response}, $u(q_s)$ is $\beta$ times its value at $\ell'=\ell$, and $\zeta_s$ is $\beta$ times its value at $\ell'=d\ge\ell$. Hence $\zeta_s\ge u(q_s)$, with equality if and only if $\ell=d$, and $\xi_s=\zeta_s$ for some $s\ge1$ if and only if $\sigma=0$. If instead $u(v_k)<0$, the same argument applied to $-u$ and the reversed path gives $u(q_s)\ge u(v_{k-s})$, with the analogous equality case~\eqref{eq:negative-tie}.
\end{remark}

\begin{proof}[Proof of \cref{thm:B}]
Part~(i) is \cref{lem:spine,lem:rayleigh}, and part~(ii) is \cref{lem:spine,prop:ties}. Part~(iii) is \cref{prop:ties}. For~(iv), strict inequality in~\eqref{eq:fit} excludes both $\ell(Q)=D-r(Q)$ and $\ell(Q)=r(Q)$.
\end{proof}

\begin{proof}[Proof of \cref{thm:A} in the nonresonant case]
Let $x$ be a maximum and $y$ a minimum of $u$. By \cref{prop:ties} and its proof, either $x=v_D$ or $x=\tip(Q)$ with~\eqref{eq:positive-tie} and $u(v_{r(Q)})>0$; in both cases $x$ is at distance $D-j$ from a spine vertex $v_j$ with $u(v_j)>0$, where $x=v_D$ corresponds to $j=D$. Likewise $y$ is at distance $i$ from a spine vertex $v_i$ with $u(v_i)<0$, where $y=v_0$ corresponds to $i=0$. By~\eqref{eq:fit}, $D-j\le j$ and $i\le D-i$, so $i\le D/2\le j$, and $i\ne j$ because $u(v_i)<0<u(v_j)$. Hence $i<j$, and the path from $y$ to $x$ goes from $y$ to $v_i$ (on the pendant path containing $y$, or trivially if $y=v_0$), then along $P$ to $v_j$, and then to $x$:
\[
 \dist(x,y)=i+(j-i)+(D-j)=D=\diam(T),
\]
the last equality by \cref{lem:spinal}.
\end{proof}

Finally, we show that the bound~\eqref{eq:fit} in \cref{thm:B} is optimal at every vertex of $P$. The proof applies \cref{thm:B} and the case of \cref{thm:A} just proved to a different spine.

\begin{proposition}[Optimality of the length bound]\label{prop:optimal}
Let $0\le k\le D$, and let $T$ be obtained from $P=(v_0,\dots,v_D)$ by attaching a single pendant path $Q$ of length $\min\{k,D-k\}+1$ at $v_k$. Then $\lambda_2(T)$ is simple, but $v_0$ and $v_D$ do not carry a global maximum and a global minimum of the Fiedler vector. Every maximum--minimum pair is still at distance $\diam(T)=D+1$.
\end{proposition}

\begin{proof}
If $k\in\{0,D\}$, then $T$ is a path with $D+2$ vertices in which $v_k$ is an interior vertex; its Fiedler vector is simple and, by~\eqref{eq:path-mode} with $D+1$ in place of $D$, strictly monotone, so $v_k$ is not extremal. Let $1\le k\le D-1$. By symmetry we may assume $k\le D/2$, so $\ell(Q)=k+1$. The path $P'=(\tip Q,\dots,q_1,v_k,v_{k+1},\dots,v_D)$ has length $D+1$, and $T$ is obtained from $P'$ by attaching the pendant path $v_{k-1}\cdots v_0$, of length $k$, at $v_k$, which is the vertex of index $k+1$ on $P'$. Since $k\le\min\{k+1,D-k\}$, \cref{lem:spinal} shows that $P'$ is a spine and $\diam(T)=D+1$. The tree is not centrally resonant with respect to $P'$, because that would require $k+1=k=\frac{D+1}2$. Hence the nonresonant case of \cref{thm:A}, proved above, gives the last assertion, and by \cref{thm:B}, $\lambda_2$ is simple and the extrema are carried by $\tip Q$ and $v_D$. With respect to $P'$, the only pendant path is $v_{k-1}\cdots v_0$, of length $k$, rooted at index $k+1$. By \cref{thm:B}\,(iii), its tip $v_0$ cannot tie with the endpoint $\tip Q$, because that would need $k=k+1$; it ties with the endpoint $v_D$ exactly when $k=(D+1)-(k+1)$, that is $D=2k$, and then $v_0$ and $v_D$ are both maxima or both minima. In either case $v_0$ and $v_D$ do not carry a maximum and a minimum.
\end{proof}

\section{The central resonance}\label{sec:resonance}

The only configuration excluded in \cref{sec:nonresonant} is the central resonance. Its Fiedler eigenspace can be computed explicitly; this proves \cref{thm:C} and completes the proof of \cref{thm:A}. Assume that $T=T(P;\Lc)$ is centrally resonant. Write $D=2h$, let $A_1,\dots,A_m$ be the legs of length $h$ at $v_h$, the first two being the halves of $P$, and recall that $m\ge3$. The remaining legs have length less than $h$. By \cref{lem:rayleigh}, $\lambda=\lambda_2(T)=\mu_D=\nu_h$; we write $\theta_h=\pi/(2h+1)$.

\begin{proof}[Proof of \cref{thm:C}]
Let $u\in\ker(L-\nu_hI)$ and $\beta=u(v_h)$. On a leg with vertices $w_1,\dots,w_\ell$, ordered by distance from $v_h$, the eigenvalue equations at these vertices say that $\psi=(u(w_1),\dots,u(w_\ell))$ satisfies $(B_\ell-\nu_hI)\psi=\beta\,e_1$. For a leg of length $\ell=h$, let $\varphi$ be the positive eigenvector of $B_h$ for $\nu_h$; by symmetry of $B_h$, $\beta\,\varphi_1=\ip{\varphi}{(B_h-\nu_hI)\psi}=\ip{(B_h-\nu_hI)\varphi}{\psi}=0$, so $\beta=0$. For a leg of length $\ell<h$, all eigenvalues of $B_\ell$ are at least $\nu_\ell>\nu_h$, so $B_\ell-\nu_hI$ is invertible and, since $\beta=0$, that leg vanishes identically. On a leg of length $h$, $(B_h-\nu_hI)\psi=0$, and since $\nu_h$ is a simple eigenvalue of $B_h$ (\cref{lem:grounded}), $\psi$ is a multiple of the eigenvector $\bigl(\sin(s\theta_h)\bigr)_{s=1}^h$. Normalizing by the value at the tip gives~\eqref{eq:star-eigenspace}. The only remaining equation is the one at $v_h$: since $u(v_h)=0$, it reads $\sum_{w\sim v_h}u(w)=0$. The neighbors of $v_h$ on the short legs contribute $0$, and the neighbor $w^{(j)}_1$ of $v_h$ on $A_j$ contributes $c_j\sin\theta_h/\sin(h\theta_h)$, so the equation reads $\sum_jc_j=0$. Conversely, every vector of this form satisfies all the equations. Hence $\ker(L-\nu_hI)$ is exactly the space described in~\eqref{eq:star-eigenspace}, of dimension $m-1\ge2$, and since $\nu_h=\lambda_2(T)$ its nonzero elements are exactly the Fiedler vectors.

If $T$ is not centrally resonant, $\lambda_2$ is simple by \cref{lem:spine}. This proves the equivalence in \cref{thm:C}.

Let $u\ne0$ be of the form~\eqref{eq:star-eigenspace}. Since $\sum_jc_j=0$, some $c_j$ are positive and some negative. The profile $\sin(s\theta_h)/\sin(h\theta_h)$ increases strictly from $0$ to $1$ for $0\le s\le h$, so $\max_Vu=\max_jc_j$ is attained exactly at the tips of the legs $A_j$ with $c_j=\max_ic_i$, and $\min_Vu$ exactly at the tips of the legs $A_j$ with $c_j=\min_ic_i$. These legs are distinct, and the tips of two distinct legs of length $h$ are at distance $2h=D$.
\end{proof}

\begin{proof}[Proof of \cref{thm:A}]
By \cref{lem:spinal}, a spinal tree is of the form $T(P;\Lc)$ with~\eqref{eq:fit}, where $P$ is a spine. If $T$ is not centrally resonant, \cref{thm:A} was proved in \cref{sec:nonresonant}; otherwise, it is the last assertion of \cref{thm:C}.
\end{proof}

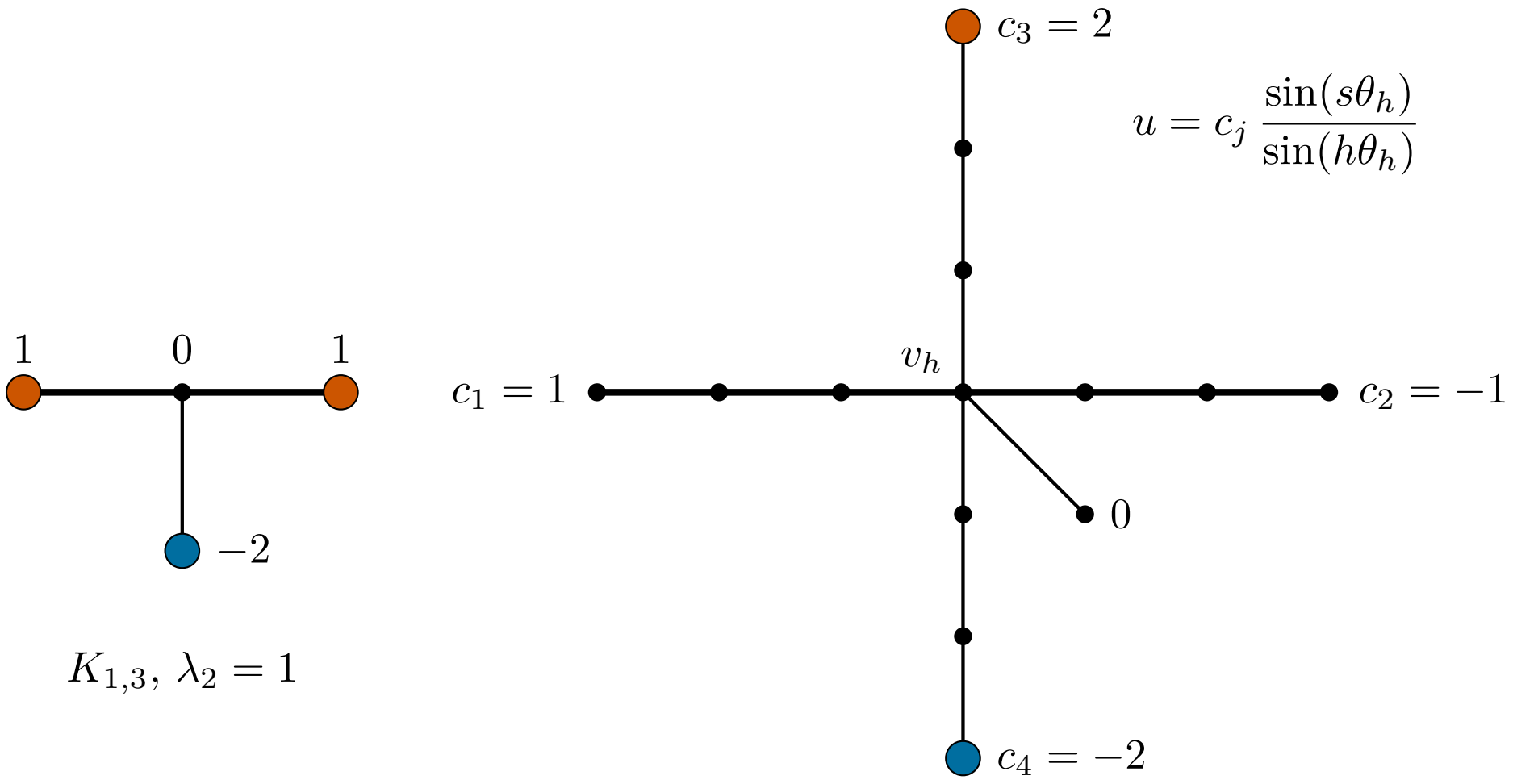
\begin{figure}[t]
\centering
\begin{tikzpicture}[x=1cm,y=1cm,
  vtx/.style={circle,fill=black,inner sep=0pt,minimum size=4.2pt},
  mx/.style={circle,fill=maxcol,draw=black,inner sep=0pt,minimum size=8pt},
  mn/.style={circle,fill=mincol,draw=black,inner sep=0pt,minimum size=8pt}]
 \begin{scope}
  \draw[line width=1.6pt] (-1.3,0) -- (1.3,0);
  \draw[thick] (0,0) -- (0,-1.3);
  \node[vtx] at (0,0) {};
  \node[mx] at (-1.3,0) {}; \node[mx] at (1.3,0) {}; \node[mn] at (0,-1.3) {};
  \node[above=3pt,font=\small] at (-1.3,0) {$1$};
  \node[above=3pt,font=\small] at (1.3,0) {$1$};
  \node[above=3pt,font=\small] at (0,0) {$0$};
  \node[right=4pt,font=\small] at (0,-1.3) {$-2$};
  \node[font=\small] at (0,-2.3) {$K_{1,3}$, $\lambda_2=1$};
 \end{scope}
 \begin{scope}[xshift=6.4cm]
  \draw[line width=1.6pt] (-3,0) -- (3,0);
  \draw[thick] (0,0) -- (0,3);
  \draw[thick] (0,0) -- (0,-3);
  \draw[thick] (0,0) -- (1.0,-1.0);
  \node[vtx] at (0,0) {};
  \foreach \s in {1,2} {\node[vtx] at (-\s,0) {}; \node[vtx] at (\s,0) {}; \node[vtx] at (0,\s) {}; \node[vtx] at (0,-\s) {};}
  \node[vtx] at (1.0,-1.0) {};
  \node[mx] at (0,3) {}; \node[mn] at (0,-3) {};
  \node[vtx] at (-3,0) {}; \node[vtx] at (3,0) {};
  \node[left=3pt,font=\small] at (-3,0) {$c_1=1$};
  \node[right=3pt,font=\small] at (3,0) {$c_2=-1$};
  \node[right=4pt,font=\small] at (0,3) {$c_3=2$};
  \node[right=4pt,font=\small] at (0,-3) {$c_4=-2$};
  \node[right=2pt,font=\small] at (1.0,-1.0) {$0$};
  \node[above left=1pt,font=\small] at (0,0) {$v_h$};
  \node[font=\small,anchor=west] at (1.25,2.2) {$u=c_j\,\dfrac{\sin(s\theta_h)}{\sin(h\theta_h)}$};
 \end{scope}
\end{tikzpicture}
\caption{Central resonance. Left: in $K_{1,3}$, with the spine through the two leaves of value $1$, the minimum lies off the spine (\cref{ex:K13}). Right: $h=3$, with four legs of length $3$ (the spine is horizontal) and one leg of length $1$, on which every Fiedler vector vanishes. For the coefficients shown, neither end of the spine is extremal, yet the maximum and the minimum are at distance $2h=D$.}
\label{fig:resonance}
\end{figure}

\begin{example}\label{ex:K13}
Take $D=2$ and attach one pendant edge at $v_1$, so that $T=K_{1,3}$ and~\eqref{eq:fit} holds with equality. Here $h=1$, $m=3$, $\lambda_2=\nu_1=1$ has multiplicity two, and the vector equal to $0$ at the center and to $1,1,-2$ at $v_0,v_2$ and the third leaf is a Fiedler vector. Both endpoints of the chosen spine are maxima, and the minimum lies off the spine (\cref{fig:resonance}). Thus \cref{thm:B}\,(ii) genuinely fails in the resonant case, while \cref{thm:A} still holds. The bound of \cref{cor:D} excludes this example.
\end{example}

\section{The question of Lederman and Steinerberger}\label{sec:LS}

In the notation of \cref{subsec:results}, the trees of~\cite[Corollary~2]{LS24} are of the form $T(P_n;\Lc)$, and \cref{cor:D} follows from \cref{thm:A,thm:B} once the indices are matched. \Cref{rem:conventions} discusses the conventions for the length of a path and the asymmetry of the bound $\min\{\kappa,n-\kappa\}-1$.

\begin{proof}[Proof of \cref{cor:D}]
Write $v_k$ for the vertex $\kappa=k+1$ of $P_n$, so that $P_n=(v_0,\dots,v_D)$ with $D=n-1$. Since $\min\{\kappa,n-\kappa\}-1=\min\{k+1,D-k\}-1$, a path attached at $v_k$ has length
\begin{equation}\label{eq:LS-bound}
 \ell\le\min\{k,D-k-1\}.
\end{equation}
This implies~\eqref{eq:fit}, because $D-k-1<D-k$, so by \cref{lem:spinal} the path $P_n$ is a spine and $\diam(T)=D=n-1$. If $D=2h$, then~\eqref{eq:LS-bound} at $k=h$ gives $\ell\le h-1$, so no pendant path of length $h$ is rooted at $v_h$ and $T$ is not centrally resonant. \Cref{thm:B} gives simplicity and the location of the extrema at $v_0$ and $v_D$, and \cref{thm:A} gives the distance statement.
\end{proof}

\begin{remark}[Conventions]\label{rem:conventions}
\Cref{cor:D} only uses that the tip of each attached path is at distance at most $\min\{\kappa,n-\kappa\}-1$ from its root. This holds whether ``a path of length $f$'' has $f$ edges and is glued at an endpoint or has $f$ vertices and is joined by a new edge (both give the same tree, the reading under which~\cite[Corollary~2]{LS24} contains caterpillars), and also if it has $f$ vertices and is glued at an endpoint. Under~\eqref{eq:LS-bound}, a pendant path of length $k$ rooted at $v_k$ is allowed when $k\le D-k-1$; by \cref{thm:B}\,(iii), if $k=k_*$ its tip shares the extremum at $v_0$ (the vertex $\kappa=1$). At the other end,~\eqref{eq:LS-bound} excludes ties, so the extremum at $v_D$ (the vertex $\kappa=n$) is attained only there.
\end{remark}

\section{Beyond spinal trees}\label{sec:beyond}

The spinal hypothesis cannot be weakened to the branching vertices lying on a common path (\cref{subsec:rose}). The computations used to test the results are summarized in \cref{subsec:computations}.

\subsection{The rose tree}\label{subsec:rose}

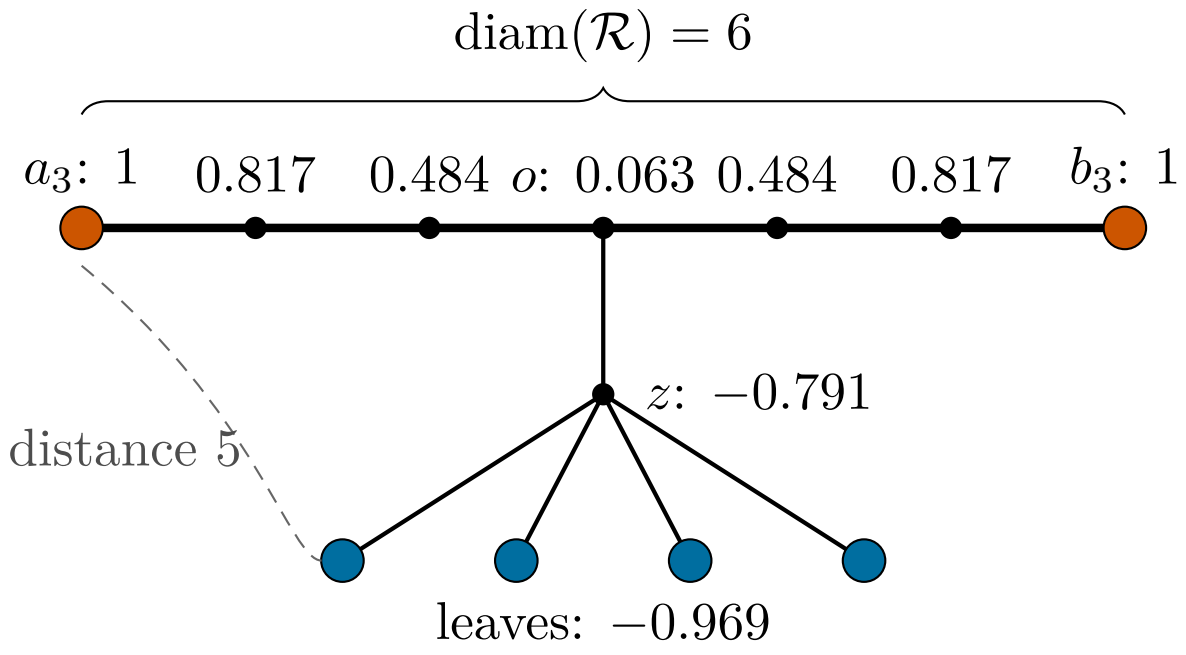
\begin{figure}[t]
\centering
\begin{tikzpicture}[x=1.15cm,y=1cm,
  vtx/.style={circle,fill=black,inner sep=0pt,minimum size=4.2pt},
  mx/.style={circle,fill=maxcol,draw=black,inner sep=0pt,minimum size=8pt},
  mn/.style={circle,fill=mincol,draw=black,inner sep=0pt,minimum size=8pt}]
 \draw[line width=1.6pt] (-3,0) -- (3,0);
 \draw[thick] (0,0) -- (0,-1.1);
 \foreach \x in {-1.5,-0.5,0.5,1.5} \draw[thick] (0,-1.1) -- (\x,-2.2);
 \foreach \x in {-2,-1,0,1,2} \node[vtx] at (\x,0) {};
 \node[vtx] at (0,-1.1) {};
 \node[mx] at (-3,0) {}; \node[mx] at (3,0) {};
 \foreach \x in {-1.5,-0.5,0.5,1.5} \node[mn] at (\x,-2.2) {};
 \node[above=3pt,font=\small] at (-3,0) {$a_3$: $1$};
 \node[above=3pt,font=\small] at (-2,0) {$0.817$};
 \node[above=3pt,font=\small] at (-1,0) {$0.484$};
 \node[above=3pt,font=\small] at (0,0) {$o$: $0.063$};
 \node[above=3pt,font=\small] at (1,0) {$0.484$};
 \node[above=3pt,font=\small] at (2,0) {$0.817$};
 \node[above=3pt,font=\small] at (3,0) {$b_3$: $1$};
 \node[right=4pt,font=\small] at (0,-1.1) {$z$: $-0.791$};
 \node[below=4pt,font=\small] at (0,-2.2) {leaves: $-0.969$};
 \draw[decorate,decoration={brace,amplitude=5pt}] (-3,0.75) -- (3,0.75) node[midway,above=6pt,font=\small] {$\diam(\mathcal R)=6$};
 \draw[densely dashed,black!60] (-3,-0.25) .. controls (-2,-1.2) and (-1.8,-2.2) .. (-1.62,-2.2);
 \node[font=\small,black!70] at (-2.75,-1.45) {distance $5$};
\end{tikzpicture}
\caption{The rose tree $\mathcal R=\mathcal R(3,3,4)$ of \cref{prop:E} and its Fiedler vector, normalized by $u(a_3)=u(b_3)=1$. Both branching vertices, $o$ and $z$, lie on a path, but not on a diameter. The maximum is attained at the ends of the diameter and the minimum at the leaves of the star, at distance $5<6$.}
\label{fig:rose}
\end{figure}

The eigenvalue equations of $\mathcal R$ can be solved by hand, and this proves \cref{prop:E}; an exact computation of the characteristic polynomial serves as a cross-check. \Cref{fig:rose} shows the tree and its Fiedler vector.

\begin{proof}[Proof of \cref{prop:E}]
Write $\lambda$ for a variable, and define polynomials $g_s$ by
\[
 g_0=1,\qquad g_1=1-\lambda,\qquad g_{s+1}=(2-\lambda)g_s-g_{s-1};
\]
thus $g_2=\lambda^2-3\lambda+1$ and $g_3=1-6\lambda+5\lambda^2-\lambda^3$. Put also $\omega(\lambda)=\lambda^2-6\lambda+1$ and $\gamma(\lambda)=\lambda^3-9\lambda^2+18\lambda-3$.

\emph{The eigenvalue equations.} Let $u$ be an eigenvector of $L_{\mathcal R}$ for an eigenvalue $\lambda\ne1$, and put $\eta=u(a_3)$, $\eta'=u(b_3)$. The equation at the leaf $a_3$ is $(1-\lambda)\eta=u(a_2)$, so $u(a_2)=\eta g_1$; the equations at $a_2$ and $a_1$ are $u(a_1)=(2-\lambda)u(a_2)-u(a_3)$ and $u(o)=(2-\lambda)u(a_1)-u(a_2)$, so $u(a_1)=\eta g_2$ and $u(o)=\eta g_3$. In the same way $u(b_2)=\eta'g_1$, $u(b_1)=\eta'g_2$ and $u(o)=\eta'g_3$. The equation at each leaf $x$ of the star is $(1-\lambda)u(x)=u(z)$; since $\lambda\ne1$, all four leaves have the same value $\rho$, and $u(z)=(1-\lambda)\rho$. The equation at $z$, which has degree five, is $(5-\lambda)u(z)-4\rho-u(o)=0$, so $u(o)=\bigl((5-\lambda)(1-\lambda)-4\bigr)\rho=\omega(\lambda)\rho$. Finally, the equation at $o$ is $(3-\lambda)u(o)-u(a_1)-u(b_1)-u(z)=0$.

\emph{The eigenvalues in $(0,0.19]$.} Let $\lambda\in(0,0.19]$ be an eigenvalue, with eigenvector $u$. Then $\lambda\ne1$. The roots of $g_3$ are the eigenvalues $2-2\cos\frac{(2j-1)\pi}{7}$ of $B_3$: read from the leaf $a_3$, the eigenvalue equations of $B_3$ on the leg $a_1a_2a_3$ are the recurrence above, and the Dirichlet condition at $o$ is $g_3(\lambda)=0$. The smallest of them is $\nu_3=2-2\cos\frac\pi7>0.198$, so $g_3(\lambda)\ne0$. If $\omega(\lambda)=0$, then $u(o)=0$, hence $\eta=\eta'=0$ and the two legs vanish, and the equation at $o$ gives $u(z)=0$, hence $\rho=0$ and $u=0$, which is impossible. So $\omega(\lambda)\ne0$ and $\rho=u(o)/\omega(\lambda)$. Since $\eta g_3(\lambda)=u(o)=\eta'g_3(\lambda)$, we get $\eta=\eta'$, and $\eta\ne0$, for otherwise $u(o)=0$, $\rho=0$ and $u=0$. Substituting $u(o)=\eta g_3$, $u(a_1)=u(b_1)=\eta g_2$ and $u(z)=(1-\lambda)\eta g_3/\omega(\lambda)$ into the equation at $o$ and multiplying by $\omega(\lambda)/\eta$ gives $\chi(\lambda)=0$, where
\begin{align*}
 \chi(\lambda)&=\bigl((3-\lambda)g_3(\lambda)-2g_2(\lambda)\bigr)\omega(\lambda)-(1-\lambda)g_3(\lambda)\\
 &=\lambda(\lambda-1)(\lambda-4)\,\gamma(\lambda),
\end{align*}
the factorization being a direct expansion. As $\lambda\notin\{0,1,4\}$, $\gamma(\lambda)=0$. Now $\gamma'(\lambda)=3\lambda^2-18\lambda+18>0$ for $0\le\lambda<3-\sqrt3\approx1.27$, and $\gamma(0)=-3$, $\gamma(0.1830)=-0.001272513<0$ and $\gamma(0.1831)=0.000208049191>0$; so $\gamma$ has exactly one root in $[0,0.19]$, and it lies in $(0.1830,0.1831)$. Conversely, for this root $\lambda_\ast$ the vector defined by $\eta=\eta'=1$ and the formulas above satisfies every equation, so $\lambda_\ast$ is an eigenvalue, and the argument shows that its eigenvectors are determined by $\eta$, so that it is simple. Hence $\lambda_2(\mathcal R)=\lambda_\ast=0.18308594727\ldots$, the last digits by bisection.

\emph{The extremal vertices.} Take $\eta=1$. On $[0.1830,0.1831]$ the polynomials $g_1$, $g_2$, $g_3$ and $\omega$ are decreasing, since their derivatives $-1$, $2\lambda-3$, $-6+10\lambda-3\lambda^2$ and $2\lambda-6$ are negative there. Evaluating at the endpoints gives
\begin{gather*}
 g_1\in(0.8169,0.8170),\qquad g_2\in(0.4842,0.4845),\\
 g_3\in(0.0628,0.0634),\qquad \omega\in(-0.0651,-0.0645),
\end{gather*}
so $\rho=g_3/\omega\in(-0.983,-0.964)$ and $u(z)=(1-\lambda_2)\rho\in(\rho,0)$. The values of $u$ are therefore $1$ at $a_3$ and $b_3$, the numbers $g_1,g_2\in(0,1)$ on the legs, $g_3\in(0,1)$ at $o$, $u(z)\in(\rho,0)$ at $z$, and $\rho\in(-1,0)$ at the leaves. The maximum $1$ is attained exactly at $a_3$ and $b_3$, the minimum $\rho$ exactly at the four leaves, and $\dist(a_3,\text{leaf})=5<6=\diam(\mathcal R)$. Finally, $o$ and $z$ lie on the path from $a_3$ to a leaf, while the unique diameter $a_3\cdots b_3$ misses $z$.
\end{proof}

As a cross-check, a computation in exact rational arithmetic gives
\[
 \det(\lambda I-L_{\mathcal R})=-\lambda(\lambda-1)^4(\lambda-4)\,\gamma(\lambda)\,g_3(\lambda),
\]
in agreement with the proof: the roots of $\gamma$ and the eigenvalues $0$ and $4$ belong to eigenvectors symmetric under exchanging the two legs of length three, the roots of $g_3$ to antisymmetric ones, and the eigenvalue $1$ has multiplicity four (three eigenvectors supported on the leaves of the star and one symmetric eigenvector with $u(z)=0$).

The script \texttt{certify\_rose.py} in~\cite{Zen26} verifies this factorization, the root count and the enclosures above in rational arithmetic, and encloses $\lambda_2$ in an interval of width $10^{-13}$. For rose trees whose two legs have the same length, Lefèvre showed that the extrema move into the star once its number of leaves exceeds a threshold of the order of the square of that length~\cite{Lef13}; $\mathcal R$ has legs of length three and a star with four leaves.

\subsection{Computations}\label{subsec:computations}

The proofs of \cref{thm:A,thm:B,thm:C} and \cref{cor:D} do not depend on any computation; the proof of \cref{prop:E} uses the exact computation described above. Three further computations, listed in \cref{tab:computations}, test the statements; each is reported together with what it does and does not show. The scripts, their outputs and a script that reruns all CPU computations are archived in~\cite{Zen26}. All three are in double precision, with ties decided at tolerance $10^{-8}$ after normalizing $\max_V|u|=1$ and eigenvalues identified at tolerance $10^{-9}$.

\begin{table}[ht]
\centering
\small
\begin{tabular}{@{}p{0.6\textwidth}r@{}}
\toprule
Computation & Trees\\
\midrule
\emph{Lemma-by-lemma audit} of~\eqref{eq:fit}-trees: exhaustive with at most one pendant path per vertex for $D\le10$ and at most two for $D\le7$; the bound~\eqref{eq:LS-bound} with at most two for $D\le8$; random trees up to $259$ vertices; designed ties; central resonances & $184\,076$\\
\emph{All trees} with $2\le|V|\le20$ (\texttt{networkx} generator) & $1\,346\,023$\\
\quad of which spinal & $731\,291$\\
\emph{Survey} of the bound~\eqref{eq:LS-bound} and of~\eqref{eq:fit} on a GPU (CuPy, float64); instances, with overlapping families & $56\,694$\\
\bottomrule
\end{tabular}
\caption{Computations. The audit checks \cref{lem:rayleigh} (bound, variance identity and equality cases), \cref{lem:response}, the multiplicity predicted by \cref{thm:C}, \cref{lem:spine}, \cref{lem:terminal} with its equality cases at every positive spine vertex, the tie sets of \cref{prop:ties}, \cref{rem:pointwise} and \cref{thm:A}.}
\label{tab:computations}
\end{table}

\emph{Audit.} No check of the audit failed. The largest eigenpair residual was $1.8\times10^{-14}$ and the largest deviation from the closed form~\eqref{eq:response} was $2.0\times10^{-11}$, attained near the resonance, where the denominators in~\eqref{eq:response} are small. In the $295$ multiple cases the eigenspace computed numerically coincided with the space described in \cref{thm:C}. The terminal comparison was tested at $1\,518\,281$ pairs (tree, positive spine vertex), and $609\,829$ maximum--minimum pairs were checked for diametrality.

\emph{All trees.} For simple $\lambda_2$ the test of \cref{thm:A} is complete up to the tie tolerance. For multiple $\lambda_2$, a basis and $60$ random vectors of the eigenspace were tested, so a failure is certain while a pass is evidence only. No spinal tree failed, and the structural statement of \cref{lem:spinal}\,(b) held for every spinal tree. Among the $614\,732$ non-spinal trees, $31\,246$ violate the conclusion of \cref{thm:A}, all but four of them with simple $\lambda_2$, and $21\,740$ of them have their branching vertices on a common path. For each $n$ with $11\le n\le20$, the number of violating trees with $n$ vertices ($0,1,5,21,72,240,757,2331,7012,20807$) coincides with the number reported by Lefèvre~\cite{Lef13}; in particular, the tree $\mathcal R$ of \cref{prop:E} is the only violation with at most twelve vertices. For twenty vertices, $51.0\%$ of the trees are spinal and $2.5\%$ violate the conclusion.

\emph{Survey.} An earlier GPU survey, with seed $20261130$, evaluated $56\,694$ instances, some trees occurring in more than one family, with up to $180$ vertices and maximum degree $66$. It found no violation of \cref{thm:A} and no failure of the prescribed endpoints under~\eqref{eq:LS-bound}. Under~\eqref{eq:fit} it found $30$ failures of the prescribed endpoints, all in centrally resonant trees, as \cref{ex:K13} predicts, since the numerically selected eigenvector of a multiple eigenvalue is arbitrary.

\section{Concluding remarks}\label{sec:remarks}

\Cref{thm:A,thm:B,thm:C} concern the combinatorial Laplacian and the eigenvalue $\lambda_2$ only; they are not claimed for the normalized Laplacian or for higher eigenvectors. Three extensions are natural: to weighted trees, to metric trees, and beyond the spinal class.

\subsection*{Weights and ties}
The ties in \cref{thm:B}\,(iii) come from exact symmetries of the unweighted Laplacian, as in \cref{fig:profile}. Poignard, Pereira and Pade conjectured that for generic edge weights the Fiedler vector has pairwise distinct coordinates~\cite{PPP18}, and this has been proved for all nonconstant eigenvectors~\cite{PGPR26}. For generic weights, therefore, extremal ties do not occur. The proofs of \cref{thm:A,thm:B,thm:C}, however, use the closed forms of \cref{lem:response}, which are special to unit weights.

\begin{question}\label{q:weights}
Does \cref{thm:A} hold for spinal trees with arbitrary positive edge weights, or at least for weights that are constant along each pendant path?
\end{question}

\subsection*{Metric trees}
Kennedy and Rohleder proved that on a star graph the hottest and coldest points of a metric tree realize the diameter~\cite[Proposition~4.12]{KR21}, and remarked that the argument extends to more general star-like graphs. Star graphs are spinal. Several steps of the proofs above have natural continuous analogues on metric trees with continuity and Kirchhoff vertex conditions: the path mode becomes a cosine, pendant responses become cosines on intervals, and \cref{lem:terminal} becomes a statement about an interval with a Dirichlet and a Neumann endpoint. Others, such as the nodal connectivity and the recurrence behind \cref{lem:spine}, would need separate arguments. This suggests the following question.

\begin{question}\label{q:metric}
Let $\Gamma$ be a compact metric tree in which some diametral path contains every vertex of degree at least three. Are the global extrema of every eigenfunction of the first nonzero Kirchhoff eigenvalue at distance $\diam(\Gamma)$ from each other?
\end{question}

\subsection*{Outside the class}
By \cref{prop:E}, being spinal cannot be replaced by the branching vertices lying on a common path. For metric trees, Kennedy and Rohleder~\cite[Proposition~4.11]{KR21} constructed examples in which the hottest and coldest points are arbitrarily close compared with the diameter, so no distance bound proportional to the diameter holds there. For combinatorial trees, the proportion of trees violating the longest path hypothesis grows from $0.18\%$ at twelve vertices to $2.5\%$ at twenty~\cite{Lef13}. Lefèvre conjectured that this proportion converges to a nonzero limit and asked whether the limit is one~\cite{Lef13}, and Lederman and Steinerberger~\cite[\S2.2]{LS24} argue heuristically that a generic tree should not have the property. The proportion of spinal trees decreases in the same range, from $91\%$ at twelve vertices to $51\%$ at twenty; whether it tends to zero is a simple combinatorial question.

\subsection*{Acknowledgments}
The authors used AI language-model assistants for the literature search, for writing and running the numerical checks, and for editing. The authors are responsible for the content.

\subsection*{Data availability}
The scripts and their outputs (the audit, the enumeration of all trees with at most twenty vertices, the exact certificate for \cref{prop:E}, the check of \cref{prop:optimal}, the data of \cref{fig:profile} and the GPU survey) are archived on Zenodo~\cite{Zen26}, \doi{10.5281/zenodo.24705441}.

\begingroup
\raggedright

\endgroup

\end{document}